\documentclass[11pt,reqno]{amsart}

\usepackage{amsmath,amssymb,amsthm}

\usepackage{mathrsfs}
\usepackage[hidelinks]{hyperref}

\theoremstyle{plain}

\newtheorem{theorem}{Theorem}[section]
\newtheorem{mainthm}{Theorem}

\newtheorem{proposition}[theorem]{Proposition}
\newtheorem{lemma}[theorem]{Lemma}

\newtheorem{corollary}[theorem]{Corollary}

\theoremstyle{remark}

\newtheorem{remark}[theorem]{Remark}

\numberwithin{equation}{section}

\newcommand{\Ric}{\operatorname{Ric}}

\newcommand{\Hess}{\operatorname{Hess}}

\newcommand{\tr}{\operatorname{tr}}

\newcommand{\divg}{\operatorname{div}}

\newcommand{\Vol}{\operatorname{Vol}}

\newcommand{\Ein}{\operatorname{Ein}}

\newcommand{\Ad}{\operatorname{Ad}}

\newcommand{\Ker}{\operatorname{ker}}

\newcommand{\Img}{\operatorname{Im}}

\newcommand{\Span}{\operatorname{span}}

\begin{document}

\title[Harmonic critical metrics and projected Ricci flow]{Harmonic Critical Metrics for the Einstein--Hilbert Functional and the Harmonic Traceless Ricci Flow}

\author{Sergey E. Stepanov}

\address{Department of Mathematics, Financial University under the Government of the Russian Federation, 49 Leningradsky Prospect, 125993 Moscow, Russia}

\email{s.e.stepanov@mail.ru}
\address{All-Russian Institute for Scientific and Technical Information, Russian Academy of Sciences, Moscow, Russia}

\author{Irina I. Tsyganok}

\address{Department of Mathematics, Financial University under the Government of the Russian Federation, 49 Leningradsky Prospect, 125993 Moscow, Russia}

\email{i.i.tsyganok@mail.ru}



\begin{abstract}
We study the harmonic variational problem for the Einstein--Hilbert functional on closed Riemannian manifolds and its relation to two volume-preserving Ricci flows. Admissible variations satisfy the Chen--Nagano condition. Harmonic critical metrics are gradient Ricci solitons and generate eternal self-similar solutions of the harmonic traceless Ricci flow. In dimension three they coincide with space-form metrics. We establish residual gauge rigidity, transversality, variational sphere criteria, and exact Ahlfors identities for the variational defect and the projected velocity. The projected flow has a normally elliptic DeTurck symbol in all dimensions $n\geq3$. In dimension three, cancellation across changes of the Killing kernel yields a uniform quadratic remainder at space forms. We prove nonlinear stability at hyperbolic metrics, normal stability at spherical and flat metrics in specified invariant classes, and unrestricted normal stability for a regularized moving-background equation near the sphere. The projected flow converges exponentially within the Berger family. Sharp integral pinching gives spherical existence criteria. In arbitrary dimension, finite harmonic deformations carry non-Ricci-flat scalar-flat metrics into conformal classes containing metrics of constant positive scalar curvature. Under a nonpositive integral Weyl contraction, zero initial relative Ricci dissipation characterizes Einstein and line--Einstein product geometries; in the conformally flat case these are spherical and cylindrical geometries. We obtain finite deformations improving relative Ricci pinching, variational criteria for rational homology spheres, spherical rigidity under upper intermediate Ricci pinching, and sharp curvature obstructions on stable minimal hypersurfaces. In dimension three the upper sectional bound is equivalent to nonnegative Ricci curvature, and the sharp quadratic Ricci pinching criterion gives spherical topology without a conformal-flatness hypothesis. The deformations simultaneously increase total scalar curvature and decrease the area of stable minimal hypersurfaces at fixed ambient volume.
\end{abstract}

\maketitle

\section{Introduction and Main Results}\label{sec:intro}

The classical Hilbert variational problem characterizes Einstein metrics as critical points of the Einstein--Hilbert functional under fixed-volume variations. Restricting the admissible variations by the Chen--Nagano condition leads to the harmonic variational problem (see also~\cite{Stepanov2027}). We develop its variational characterization, its relation to two volume-preserving Ricci flows, and the analytical stability and geometric rigidity of their equilibria.

Let $(M^n, g)$ be a connected closed Riemannian manifold, $n \ge 3$, and set

\begin{equation}\label{eq:def_S_B}
\mathcal S_g = \int_M s_g \, dv_g, \qquad B_g(h) = \delta_g h + \frac{1}{2} d(\tr_g h), \qquad (\delta_g h)_j = -\nabla^i h_{ij}.
\end{equation}

Following Chen and Nagano~\cite{ChenNagano1984}, the condition $B_g(h) = 0$ is the harmonic symmetric-tensor condition. The admissible first-order volume-preserving directions form

\begin{equation}\label{eq:def_Vg}
\mathcal V_g = \left\{ h \in C^\infty(S^2 T^*M) : B_g(h) = 0, \quad \int_M \tr_g h \, dv_g = 0 \right\}.
\end{equation}

The divergence of a one-form is $\delta_g\theta=-\nabla^i\theta_i$. The formal adjoint of $B_g$ is
\begin{equation}\label{eq:Bg_adjoint}
 B_g^*\theta=\delta_g^*\theta+\tfrac12(\delta_g\theta)g,
 \qquad \delta_g^*\theta=\tfrac12\mathcal L_{\theta^\sharp}g.
\end{equation}
We use $\Delta_g=\nabla^i\nabla_i$ (nonpositive on functions), $\Vol_g=\Vol(M,g)$ and $\bar s_g=\Vol_g^{-1}\int_Ms_g\,dv_g$. The contracted Bianchi identity is $B_g(\Ric_g)=0$, and $B_g(g)=0$. Write $\Ein_g=\Ric_g-(s_g/2)g$, $\Ric_g^0=\Ric_g-(s_g/n)g$ and $H_g=\Ric_g-(\bar s_g/n)g$. In particular $H_g\in\mathcal V_g$. Denote by $\mathcal P_g$ the orthogonal projection onto the closed $L^2(g)$ realization of $\mathcal V_g$ (with the differential constraint interpreted distributionally). The harmonic traceless Ricci flow is $\partial_t g=-2\mathcal P_g(\Ric_g^0)$. The distribution $g\mapsto\mathcal V_g$ is not assumed integrable.

\begin{remark}[Historical background]\label{rem:history}

The differential condition $B_g(h)=0$ links three developments in differential geometry and mathematical physics. Its gauge-theoretic antecedent is de Donder's harmonic-coordinate condition in general relativity~\cite{deDonder1921}, whose linearization is closely related to the Bianchi gauge. In his original Ricci flow paper~\cite[\S4, pp.~261--262]{Hamilton1982}, Hamilton introduced the first-order operator $L_g=-B_g$ (with our divergence convention) and used the contracted Bianchi identity $L_g(\Ric_g)=0$ as an integrability condition in the Nash--Moser proof of short-time existence. DeTurck subsequently obtained a gauge-modified, strictly parabolic formulation~\cite{DeTurck1983}.

The Bianchi operator also describes the analytical structure of the classical Ricci flow: for every nonzero covector $\xi$,
\[
 \ker\sigma_\xi(B_g)=\operatorname{Im}\sigma_\xi\bigl(D_g(-2\Ric)\bigr).
\]
On this subspace the symbol of the linearized Ricci velocity is $-|\xi|^2 I$ in the convention $\nabla\mapsto i\xi$ (cf.~\cite[p.~124]{ChowLuNi2006}, where the opposite symbol convention is used). In an intrinsic geometric approach, Chen and Nagano~\cite{ChenNagano1984} studied harmonic metrics via the harmonicity of the identity map $\mathrm{id}\colon(M,g)\to(M,G)$, equivalently $B_g(G)=0$. They established the infinite-dimensionality of $\mathcal H_g=\ker B_g$; see also~\cite{Chen2020}. In our theory this same kernel determines the admissible directions of the Einstein--Hilbert variational problem, and its volume-preserving part $\mathcal V_g$ is the target of the orthogonal projection defining the harmonic traceless Ricci flow.

\end{remark}

The harmonic traceless Ricci flow is a second-order nonlocal evolution whose velocity is the unique $L^2(g)$-closest element of $\mathcal V_g$ to $-2\Ric_g^0$. It preserves total volume without a separate scalar normalization term. The volume-normalized Ricci velocity is also admissible, but generally differs from the projected velocity. The projection is essential analytically: the unprojected traceless Ricci equation and the restricted ascending Einstein--Hilbert direction possess unstable scalar principal modes, whereas the projected flow is normally elliptic after the DeTurck modification in the smooth elliptic regimes of Theorem~\ref{thm:symbol}.

Constant scalar curvature provides a common framework for the variational and dynamical theories in every dimension $n\geq3$. On the class of metrics with constant scalar curvature, the classical and harmonic fixed-volume variational principles have the same critical metrics, namely the Einstein metrics. At every metric in this class the velocities of the harmonic traceless and volume-normalized Ricci flows agree, and their stationary metrics coincide with the harmonic critical metrics. In fact, the equality of the two velocities characterizes constant scalar curvature (Corollary~\ref{cor:csc_rigidity} and Theorem~\ref{thm:stationary}).

The conformal transformation of the Chen--Nagano condition further clarifies the distinction between the harmonic variational problem and the Yamabe problem (Remarks~\ref{rem:conformal_B} and~\ref{rem:yamabe_weyl}).

The following three theorems organize the results.

\begin{mainthm}[Variational and dynamical characterization]\label{main:A}
Let $(M^n,g)$ be a connected closed Riemannian manifold of dimension $n\geq3$. The following conditions are equivalent:
\begin{enumerate}
\item[(i)] $g$ is a harmonic critical metric for $\mathcal S_g$;
\item[(ii)] there exists a smooth function $f$ such that $\Ric_g+\Hess_g f=(\bar s_g/n)g$;
\item[(iii)] $\mathcal P_g(\Ric_g^0)=(n-2)H_g/n$.
\end{enumerate}
If these conditions hold, the projected flow admits the eternal self-similar solution $\varphi_t^*g$, where $\varphi_t$ is generated by $(n-2)\nabla^g f/n$. The stationary metrics of the projected flow are precisely the Einstein metrics. In dimension three these coincide with all harmonic critical metrics and all space-form metrics. In dimension $n\geq4$ a closed simply connected manifold admits a locally conformally flat harmonic critical metric if and only if it is diffeomorphic to $S^n$.
\end{mainthm}

\begin{mainthm}[Analytical structure and stability]\label{main:B}
The DeTurck symbol of the projected evolution in the smooth elliptic regimes has eigenvalues $- |\xi|^2$ and $-(n-2)^2|\xi|^2/n^2$ for $n\geq3$. In dimension three the original flow is locally well-posed at metrics without Killing fields and in the invariant classes specified in Section~\ref{sec:analysis}. At every closed three-dimensional space form $b$, its projected curvature satisfies the rank-independent estimate
\[
 \|\mathcal P_{b+h}(\Ric_{b+h}^0)-\mathcal P_bD(\Ric^0)_b(h)\|_{L^2(b)}
 \leq C\|h\|_{C^1(b)}\|h\|_{H^2(b)},\qquad \delta_b h=0.
\]
All sufficiently small smooth fixed-volume perturbations of a closed hyperbolic three-metric converge exponentially to a hyperbolic metric under the original flow. For a space form $b$ with curvature $\kappa\geq0$, exponential convergence to a metric of sectional curvature $\kappa$ holds for sufficiently small smooth fixed-volume perturbations invariant under a compact group $G\subset\operatorname{Isom}(b)$ satisfying $(\ker B_b^*)^G=\{0\}$ and, when $\kappa>0$, $\{u:-\Delta_bu=3\kappa u\}^G=\{0\}$. On the round sphere the regularized moving-gauge equation has unrestricted normal stability.
\end{mainthm}

\begin{mainthm}[Integral rigidity and global homogeneous dynamics]\label{main:C}
Let $g_0$ be a closed three-dimensional metric of constant positive scalar curvature. If its harmonic variational defect $\mathcal N(g_0)$, defined in Section~\ref{sec:projected}, satisfies
\[
 \mathcal N(g_0)^2\leq \frac{s_{g_0}^2}{24}\Vol_{g_0},
\]
then the manifold admits a spherical harmonic critical metric of the same volume, stationary for both volume-preserving flows. On $SU(2)$, every positive Berger metric generates a unique global trajectory in the Berger family of the original projected flow, converging exponentially to the round metric of the same volume. The traceless Ricci energy is not necessarily nonincreasing along these trajectories.
\end{mainthm}

Theorem~\ref{thm:ahlfors_velocity} further decomposes the projected curvature and the variational defect by the Ahlfors operator. Theorem~\ref{thm:sharp_harmonic_pinching} gives sharp spherical existence criteria in the harmonic variational variables, using the recent integral pinching theorem of Wang and Wei~\cite{WangWei2026}. Theorem~\ref{thm:relative_dissipation} establishes initial dissipation of relative Ricci pinching at metrics of constant positive scalar curvature, with the spherical and locally cylindrical geometries as the exact equality cases. Corollary~\ref{cor:finite_relative} gives finite volume-preserving harmonic deformations of non-Einstein constant-scalar-curvature metrics of positive Ricci curvature that strictly improve both the integral and the maximum of relative Ricci pinching.

Section~\ref{sec:geometric_rigidity} develops the geometric applications in arbitrary dimension. Theorem~\ref{thm:scalarflat_harmonic} realizes the classical scalar-flat rigidity principle by a finite harmonic deformation into a conformal class of positive Yamabe type. Theorem~\ref{thm:relative_all_n} characterizes Einstein and line--Einstein product geometries by initial relative curvature dissipation under an integral Weyl sign condition. Theorems~\ref{thm:petersen_variational} and~\ref{thm:petersen_lcf} connect the harmonic variational quantities with the upper intermediate Ricci pinching theorem of Li, Matinpour and Petersen~\cite{LiMatinpourPetersen2026}, giving rational homology sphere criteria and a spherical/cylindrical classification in the locally conformally flat class. Proposition~\ref{prop:three_petersen} and Corollary~\ref{cor:three_petersen_sphere} give the three-dimensional Ricci interpretation of the upper sectional bound and its relation to the sharp spherical pinching criterion. Theorem~\ref{thm:minimal_area_harmonic} and Corollary~\ref{cor:minimal_pinching} link finite harmonic deformation to stable minimal hypersurfaces and the sharp cylindrical pinching constant.

Theorem~\ref{main:A} is proved in Sections~\ref{sec:rigidity} and~\ref{sec:projected}; Theorem~\ref{main:B} in Sections~\ref{sec:analysis} and~\ref{sec:stability}; Theorem~\ref{main:C} in Section~\ref{sec:berger}. Sections~\ref{sec:rigidity} and~\ref{sec:projected} also develop the residual gauge theory, topological applications and curvature identities.

\section{Variational Characterization, Residual Gauge, and Topological Rigidity}\label{sec:rigidity}
\subsection{The harmonic variational principle}
\begin{theorem}[Harmonic variational characterization]\label{thm:char}

Let $(M^n, g)$ be a connected closed Riemannian manifold, $n \ge 3$. Then $g$ is critical for the Einstein-Hilbert functional with respect to every first-order volume-preserving Chen-Nagano variation if and only if $(M^n, g)$ is a gradient Ricci soliton. Equivalently, there exist a smooth function $f$ and a constant $\lambda$ such that $\Ric_g + \Hess_g f = \lambda g$. Necessarily, $\lambda = \bar{s}_g / n$.

\end{theorem}

\begin{proof}

Set $\mathcal H_g=\Ker B_g$; thus $\mathcal V_g=\mathcal H_g\cap\{g\}^\perp$ on smooth tensors. The principal symbol of $B_g^*$ is injective for $n \ge 3$; hence $B_g B_g^*$ is elliptic. On a closed manifold, elliptic regularity yields the $L^2$-orthogonal decomposition

\[
C^\infty(S^2 T^*M) = \Img B_g^* \oplus_{L^2} \Ker B_g.
\]

Since $B_g(g) = 0$, we also have $\mathcal H_g = \mathcal V_g \oplus \Span\{g\}$ orthogonally. The first variation of $\mathcal S$ is

\[
D\mathcal S_g(h) = -\int_M \langle \Ein_g, h \rangle \, dv_g.
\]

Consequently, $D\mathcal S_g(h) = 0$ for every $h \in \mathcal V_g$ if and only if there are a smooth one-form $\theta$ and a real constant $c$ for which

\[
\Ein_g = B_g^* \theta + c g.
\]

Taking the trace, using $\tr_g \Ein_g = -\frac{n-2}{2} s_g$ and $\tr_g(B_g^* \theta) = \frac{n-2}{2}\delta_g \theta$, and integrating over $M$, we obtain

\[
c = -\frac{n-2}{2n}\bar s_g.
\]

Here $\int_M \delta_g \theta \, dv_g = 0$ by Stokes' theorem. Since $n \ge 3$, the pointwise trace of the resulting Euler-Lagrange equation also gives $s_g + \delta_g \theta = \bar{s}_g$. Substitution into the tensor equation now yields

\[
\Ric_g = \delta_g^* \theta + \frac{\bar{s}_g}{n} g.
\]

Putting $X = -\theta^\sharp$ and $\lambda = \bar{s}_g / n$, we conclude that

\[
\Ric_g + \frac{1}{2}\mathcal{L}_X g = \lambda g.
\]

Thus $(M^n, g, X)$ is a compact Ricci soliton. By Perelman's gradient characterization of compact Ricci solitons~\cite{Perelman2002}, there exists a smooth function $f$ such that $\Ric_g + \Hess_g f = \lambda g$.

Conversely, suppose $\Ric_g + \Hess_g f = \lambda g$ on a closed manifold. Tracing and integrating gives $\lambda = \bar{s}_g / n$. Set $\theta = -df$. Then $\delta_g^* \theta = -\Hess_g f$ and $\delta_g \theta = \Delta_g f$. The soliton trace identity is $s_g + \Delta_g f = \bar{s}_g$, and therefore

\[
\Ein_g = B_g^* \theta - \frac{n-2}{2n}\bar{s}_g g.
\]

For each $h \in \mathcal V_g$, the adjoint relation and the volume constraint imply

\[
\int_M \langle B_g^* \theta, h \rangle \, dv_g = \int_M \langle \theta, B_g(h) \rangle \, dv_g = 0, \qquad \int_M \tr_g h \, dv_g = 0.
\]

Hence $D\mathcal S_g(h) = 0$ for every admissible $h$, proving harmonic criticality. Moreover, if $\theta$ is any one-form satisfying the Euler-Lagrange equation, then $\delta_g^*(\theta + df) = 0$; thus $\theta = -df + \eta$, where $\eta^\sharp$ is a Killing vector field.

\end{proof}

\begin{corollary}[Constant scalar curvature and common equilibria]\label{cor:csc_rigidity}
Let $(M^n,g)$ be a connected closed Riemannian manifold of dimension $n\geq3$ with constant scalar curvature. Then the following conditions are equivalent:
\begin{enumerate}
\item[(i)] $g$ is a harmonic critical metric for the Einstein--Hilbert functional;
\item[(ii)] $g$ is critical for the Einstein--Hilbert functional under all first-order volume-preserving variations;
\item[(iii)] $g$ is an Einstein metric;
\item[(iv)] $g$ is stationary for the volume-normalized Ricci flow;
\item[(v)] $g$ is stationary for the harmonic traceless Ricci flow.
\end{enumerate}
Moreover, at every metric of constant scalar curvature the two flow velocities coincide:
\[
 -2\mathcal P_g(\Ric_g^0)=-2\Ric_g+\frac{2\bar s_g}{n}g.
\]
\end{corollary}

\begin{proof}
By Theorem~\ref{thm:char}, harmonic criticality implies that
$\Ric_g+\Hess_g f=(\bar s_g/n)g$. Taking the trace yields
\[
 \Delta_g f=\bar s_g-s_g=0.
\]
By the Hopf maximum principle on a connected closed manifold, $f$ is constant. Hence $\Ric_g=(s_g/n)g$, proving that \textup{(i)} implies \textup{(iii)}. The classical fixed-volume variational principle identifies \textup{(ii)} with \textup{(iii)} (see~\cite{Besse1987}), and \textup{(ii)} implies \textup{(i)} by restriction of the admissible directions.

Since $s_g=\bar s_g$, we have $\Ric_g^0=H_g\in\mathcal V_g$, so $\mathcal P_g(\Ric_g^0)=\Ric_g^0=H_g$. This gives the asserted equality of velocities. Their common velocity vanishes precisely when $\Ric_g^0=0$, which proves the equivalence of \textup{(iii)}, \textup{(iv)} and \textup{(v)}.
\end{proof}

\begin{remark}[Conformal behavior of the Chen--Nagano constraint]\label{rem:conformal_B}
The harmonic variation constraint is not conformally invariant in general for $n\geq3$. Under $\widetilde g=e^{2\varphi}g$, $\varphi\in C^\infty(M)$, the Levi-Civita connection transforms by
\[
 \widetilde\nabla_XY-\nabla_XY=d\varphi(X)Y+d\varphi(Y)X-g(X,Y)\nabla^g\varphi.
\]
Contracting the covariant derivative of a symmetric covariant two-tensor $h$ with $\widetilde g^{-1}$ gives
\[
 \delta_{\widetilde g}h=e^{-2\varphi}\bigl(\delta_gh-(n-2)h(\nabla^g\varphi,\cdot)
                   +(\tr_gh)d\varphi\bigr).
\]
Since $\tr_{\widetilde g}h=e^{-2\varphi}\tr_gh$, the trace term in the Bianchi operator cancels the last term, yielding
\begin{equation}\label{eq:conformal_B_fixed}
 B_{\widetilde g}(h)=e^{-2\varphi}\bigl(B_g(h)-(n-2)h(\nabla^g\varphi,\cdot)\bigr).
\end{equation}
For a conformally transported variation the product rule instead gives
\begin{equation}\label{eq:conformal_B_weighted}
 B_{\widetilde g}(e^{2\varphi}h)=B_g(h)-n h(\nabla^g\varphi,\cdot)
                       +(\tr_gh)d\varphi.
\end{equation}
Thus, for $h\in\ker B_g$, preservation of harmonicity of the fixed tensor $h$ in dimension $n\geq3$ requires $h(\nabla^g\varphi,\cdot)=0$; for the transported tensor it is equivalent to $n h(\nabla^g\varphi,\cdot)=(\tr_gh)d\varphi$. These conditions are distinct. For the volume constraint, one has
\[
 (\tr_{\widetilde g}h)dv_{\widetilde g}=e^{(n-2)\varphi}(\tr_gh)dv_g,\qquad
 (\tr_{\widetilde g}(e^{2\varphi}h))dv_{\widetilde g}=e^{n\varphi}(\tr_gh)dv_g.
\]
In dimension two, the first transformation preserves both the kernel and the integral trace constraint for the fixed covariant tensor; the conformal transport need not do so. In dimension $n\geq3$, noninvariance occurs even for trace-free variations: on the flat torus take $h=dx_1^2-dx_2^2$ and a nonconstant periodic function $\varphi=\varphi(x_1)$. Then $h\in\mathcal V_g$, but neither $h$ nor $e^{2\varphi}h$ satisfies the transformed Bianchi constraint.

In fact, requiring preservation of harmonicity under every conformal change gives a rigidity statement. If $B_g(h)=0$ and $B_{e^{2\varphi}g}(h)=0$ for every smooth $\varphi$, then~\eqref{eq:conformal_B_fixed} implies $h=0$ for $n\geq3$, since $d\varphi$ can be prescribed arbitrarily at each point. For the transported tensor, the condition $B_{e^{2\varphi}g}(e^{2\varphi}h)=0$ for every $\varphi$ instead implies, by~\eqref{eq:conformal_B_weighted}, that $nh=(\tr_g h)g$. Writing $h=ug$, we have
\[
 B_g(ug)=\frac{n-2}{2}\,du.
\]
Consequently $B_g(h)=0$ forces $u$ to be constant on the connected manifold. The only such transported harmonic variations are homothetic, and the integral volume constraint eliminates even these. In particular,
\[
 \mathcal V_g\cap\{ug:u\in C^\infty(M)\}=\{0\},\qquad n\geq3.
\]

This also gives a dynamical obstruction to the use of the volume-normalized Yamabe flow within the harmonic distribution. Its velocity is $\partial_t g=(\bar s_g-s_g)g$, and hence
\[
 B_g(\partial_t g)=-\frac{n-2}{2}\,ds_g.
\]
For $n\geq3$, this velocity belongs to $\mathcal V_g$ if and only if $s_g$ is constant, in which case $\partial_t g=0$. Thus no nonstationary normalized Yamabe trajectory is everywhere tangent to the Chen--Nagano distribution. In contrast, the velocities of both volume-preserving Ricci flows considered here belong to $\mathcal V_g$. The Yamabe flow may be used to prepare a constant-scalar-curvature metric when it converges, but it does not itself provide a nontrivial evolution within the harmonic variation constraint.

The solution of the Yamabe problem (see~\cite{Aubin,LeeParker1987}) supplies a constant-scalar-curvature metric $g_Y$ within a given conformal class. It makes the fixed-volume conformal first variation of $\mathcal S$ vanish. However, the contracted Bianchi identity gives $\delta_{g_Y}\Ric_{g_Y}^0=0$, so $\Ric_{g_Y}^0$ is a transverse-traceless admissible direction. By Corollary~\ref{cor:csc_rigidity}, the restricted first variation vanishes in all admissible directions precisely when $g_Y$ is Einstein. Quantitatively, the remaining defect defined in Section~\ref{sec:defect} is
\[
 \mathcal N(g_Y)^2=\int_M|\Ric_{g_Y}^0|^2\,dv_{g_Y},
\]
as follows from~\eqref{eq:defect_csc}. Thus the constant-scalar-curvature condition and harmonic criticality have different variational content.
\end{remark}

\subsection{Three-dimensional rigidity}

The three-dimensional case is distinguished from the higher-dimensional theory. Already in real dimension four, compact non-Einstein gradient shrinking K\"ahler-Ricci solitons exist (the Koiso-Cao example; see~\cite{Cao2006}); by Theorem~\ref{thm:char} they are harmonic critical but not critical in the classical fixed-volume Hilbert problem. In dimension three, by contrast, the two variational problems have precisely the same critical metrics.

\begin{theorem}\label{thm:rigidity}
Let $(M^3, g)$ be a connected closed Riemannian manifold. The following conditions are equivalent:
\begin{enumerate}
\item[(i)] $g$ is critical for $\mathcal S$ in every direction $h \in \mathcal V_g$;
\item[(ii)] $g$ admits a (necessarily gradient) compact Ricci-soliton structure;
\item[(iii)] $g$ is an Einstein metric;
\item[(iv)] $g$ has constant sectional curvature $\kappa \in \mathbb{R}$;
\item[(v)] $g$ is a stationary solution of the volume-normalized Ricci flow.
\end{enumerate}
Thus restricted harmonic criticality and ordinary fixed-volume criticality coincide for compact three-manifolds. Moreover, $\lambda = 2\kappa$ and $s_g = \bar{s}_g = 6\kappa$.
\end{theorem}

\begin{proof}
The first two conditions are equivalent by Theorem~\ref{thm:char}. By Ivey's classification~\cite{Ivey1993}, every compact three-dimensional Ricci soliton has constant sectional curvature. Conversely a space-form metric satisfies $\Ric_g=2\kappa g$ and is therefore Einstein and a gradient soliton with constant potential. In dimension three the curvature tensor is determined by the Ricci tensor, so an Einstein metric has constant sectional curvature. The classical first-variation principle identifies Einstein metrics as the unrestricted fixed-volume critical points of $\mathcal S$~\cite{Besse1987}. The normalized Ricci velocity vanishes precisely at an Einstein metric, by its defining formula and Schur's lemma. This proves all equivalences; taking traces gives the numerical identities.
\end{proof}

\begin{remark}\label{rem:thurston}
The shrinking condition $\lambda > 0$ is equivalent to $\kappa > 0$. Harmonic critical metrics on closed three-manifolds also include flat ($\lambda = 0$) and hyperbolic ($\lambda < 0$) space forms. No other Thurston model occurs as the constant-curvature geometry of such a metric. This statement concerns compact critical metrics and does not classify noncompact homogeneous Ricci solitons.
\end{remark}

\subsection{Residual harmonic gauge and transversality}\label{sec:gauge}
The proof of Theorem~\ref{thm:char} gives the restricted Euler--Lagrange equation
\begin{equation}\label{eq:restricted_EL}
\Ein_g = B_g^* \theta - \frac{n-2}{2n}\bar{s}_g g.
\end{equation}

\begin{theorem}\label{thm:gauge}
For a compact three-dimensional harmonic critical metric, every one-form $\theta$ satisfying~\eqref{eq:restricted_EL} is dual to a Killing vector field, and conversely every Killing one-form satisfies~\eqref{eq:restricted_EL}. More precisely: if $\kappa < 0$, then $\theta = 0$; if $\kappa = 0$, the admissible one-forms form the $b_1(M)$-dimensional space of parallel one-forms; and if $\kappa > 0$, they form the finite-dimensional space of Killing one-forms of the spherical space form $S^3/\Gamma$, isomorphic to the centralizer of $\Gamma$ in $\mathfrak{so}(4)$ (of dimension at most $6$, with equality precisely for $S^3$ and $\mathbb{R}P^3$).
\end{theorem}

\begin{proof}
By Theorem~\ref{thm:rigidity}, $\Ric_g = 2\kappa g$ and $s_g = \bar{s}_g = 6\kappa$. Thus~\eqref{eq:restricted_EL} reduces to $B_g^* \theta = 0$. Taking the trace of~\eqref{eq:Bg_adjoint} in dimension three yields $\tr_g(B_g^* \theta) = \frac{1}{2}\delta_g \theta$, so $\delta_g \theta = 0$ and consequently $\delta_g^* \theta = 0$, which is the Killing equation for $\theta^\sharp$. Conversely, a Killing field has zero divergence and satisfies $B_g^* \theta = 0$. For a Killing field $K$ on a closed manifold, the Bochner identity implies

\[\int_M |\nabla K|^2 \, dv_g = \int_M \Ric_g(K, K) \, dv_g.\]

If $\kappa < 0$, the right-hand side is nonpositive, hence $K = 0$. If $\kappa = 0$, then $\nabla K = 0$, so $K^\flat$ is harmonic and spans a space of dimension $b_1(M) \in \{0, 1, 2, 3\}$ (in particular, $\theta = 0$ on the Hantzsche-Wendt manifold, where $b_1(M) = 0$). By Hodge theory and the Bochner formula, every harmonic one-form on a compact flat manifold is parallel. For $\kappa > 0$, the Killing algebra of $S^3/\Gamma$ is the centralizer of $\Gamma$ in $\mathfrak{so}(4)$.

To spell out the final group-theoretic step, the centralizer is the fixed-point subalgebra of the adjoint action of $\Gamma$ on $\mathfrak{so}(4)$. Since $\dim \mathfrak{so}(4) = 6$, a six-dimensional centralizer means $\Ad(\gamma) = \mathrm{id}$ for every $\gamma \in \Gamma$. Hence $\Gamma \subset \ker \Ad = Z(\mathrm{SO}(4)) = \{\pm I\}$. The corresponding spherical space forms are $S^3$ and $\mathbb{R}P^3$.
\end{proof}

The relation between infinitesimal harmonic transformations and the Yano
operator was investigated in~\cite{StepanovShandra2003,StepanovTsyganokMikes2013}.
We next consider pure-gauge deformations of the metric.

\begin{corollary}[Transversality of the Chen-Nagano gauge]
\label{cor:gauge_transversality}
Let $(M^3,g)$ be a connected closed Riemannian three-manifold with a
harmonic critical metric. For every smooth vector field $X$ on $M^3$,
the condition $B_g(\mathcal L_Xg)=0$ is equivalent to $X$ being a
Killing vector field (that is, $\mathcal L_Xg=0$).
Consequently,
\[
 \mathcal V_g\cap\{\mathcal L_Xg:X\in\Gamma(TM)\}=\{0\}.
\]
\end{corollary}

\begin{proof}
By Theorem~\ref{thm:rigidity}, the metric $g$ has constant sectional
curvature $\kappa$, so $\Ric_g=2\kappa g$. Put $\theta=X^\flat$.
By the Yano-operator identity for infinitesimal harmonic
transformations established in~\cite{StepanovShandra2003}
(see also~\cite{StepanovTsyganokMikes2013}),
\[
 B_g(\mathcal L_Xg)=\square_g\theta,
 \qquad \square_g=\Delta_H-4\kappa I,
\]
where $\Delta_H=d\delta_g+\delta_gd$ is the nonnegative Hodge-de Rham
Laplacian. Here $\mathcal L_Xg=2\delta_g^*\theta$, consistently with
our normalization of $\delta_g^*$.

Suppose that $B_g(\mathcal L_Xg)=0$. The Hodge decomposition gives
\[
 \theta=du+\eta,\qquad \delta_g\eta=0,
 \qquad\int_Mu\,dv_g=0.
\]
Since $\square_g=\Delta_H-4\kappa I$ preserves exact and co-closed
one-forms, the orthogonality of these two components yields
$\square_g(du)=0$ and $\square_g\eta=0$.
The exact component therefore satisfies
\[
 d(\Delta_gu+4\kappa u)=0,
\]
where $\Delta_g=\operatorname{div}_g\nabla$ is the scalar Laplacian
with nonpositive spectrum. By the mean-zero normalization,
\[
 (\Delta_g+4\kappa)u=0.
\]
If $\kappa\leq 0$, integration by parts implies $u=0$.
If $\kappa>0$, lifting $u$ to the round universal covering sphere
of curvature $\kappa$ gives a solution of the same equation.
The eigenvalues of $-\Delta_g$ on that sphere are
$\kappa\ell(\ell+2)$, $\ell=0,1,2,\ldots$; none equals $4\kappa$.
Thus $u=0$ in this case as well.

We conclude that $\theta=\eta$, $\delta_g\theta=0$, and
$B_g(\mathcal L_Xg)=0$. By the adjoint relation and
$B_g^*\theta=\frac12\mathcal L_Xg$, it follows that
\[
 0=\int_M\langle B_g(\mathcal L_Xg),\theta\rangle\,dv_g
 =\frac12\int_M|\mathcal L_Xg|^2\,dv_g.
\]
Consequently $\mathcal L_Xg=0$, and the converse is immediate.
Finally,
\[
 \int_M\operatorname{tr}_g(\mathcal L_Xg)\,dv_g
 =2\int_M\operatorname{div}_gX\,dv_g=0.
\]
Thus every pure-gauge variation on a closed manifold satisfies the
first-order volume constraint, and the asserted intersection is trivial.
\end{proof}

\subsection{Self-similar Ricci flow and topological applications}\label{sec:flow_topology}

\begin{proposition}[Ricci-flow directions are admissible Chen-Nagano variations]\label{prop:flow_admissible}
Let $(M^n, g(t))$, $n \ge 3$, be a smooth solution of the volume-normalized Ricci flow on a connected closed manifold. At every time $t$ for which the solution exists, its instantaneous velocity

\[h_g := \partial_t g = -2\Ric_g + \frac{2}{n}\bar{s}_g g\]

belongs to the admissible space $\mathcal V_g$ defined in~\eqref{eq:def_Vg}. Equivalently,

\[B_g(h_g) = 0, \qquad \int_M \tr_g h_g \, dv_g = 0.\]

\end{proposition}

\begin{proof}
The contracted Bianchi identity and $B_g(g)=0$ give $B_g(h_g)=0$, since $\bar s_g$ is spatially constant. Furthermore,

\[\int_M \tr_g h_g \, dv_g = -2\int_M s_g \, dv_g + 2\bar{s}_g \Vol(M,g) = 0.\]

Thus $h_g \in \mathcal V_g$ at every time under consideration.
\end{proof}

Proposition~\ref{prop:flow_admissible} concerns the instantaneous tangent direction in the varying space $\mathcal V_{g(t)}$; it does not identify the normalized flow with a gradient flow of the Einstein--Hilbert functional.

\begin{corollary}\label{cor:explicit_flow}
Let $(M^3, g)$ satisfy Theorem~\ref{thm:rigidity} and have sectional curvature $\kappa$. The unique unnormalized Ricci flow starting at $g$ is
\begin{equation}\label{eq:unnorm_flow}
g(t) = (1 - 4\kappa t)g, \qquad s_{g(t)} = \frac{6\kappa}{1 - 4\kappa t}
\end{equation}
for the times when $1 - 4\kappa t > 0$. If $\kappa > 0$, extinction occurs at $T = (4\kappa)^{-1}$; if $\kappa = 0$, the solution is stationary; and if $\kappa < 0$, it expands for all $t \ge 0$. Under the volume-normalized flow
\begin{equation}\label{eq:norm_flow}
\partial_t g = -2\Ric_g + \frac{2}{3}\bar{s}_g g,
\end{equation}
$g(t) = g$ for all $t \ge 0$.
\end{corollary}

\begin{proof}
Since $\Ric_g = 2\kappa g$ and the Ricci tensor as a $(0,2)$-tensor is invariant under a spatially constant rescaling of the metric, the right-hand side of the Ricci flow is $-4\kappa g$, which gives~\eqref{eq:unnorm_flow}. The formula for scalar curvature follows from scaling. Since $\bar{s}_g = 6\kappa$, the two terms in~\eqref{eq:norm_flow} cancel. The asserted uniqueness is the standard uniqueness of smooth Ricci flow on a compact manifold.
\end{proof}

\begin{corollary}\label{cor:finite_pi1}
Let $(M^3,g)$ be a connected closed harmonic critical three-manifold with finite fundamental group. Then $g$ has positive sectional curvature ($\kappa > 0$) and $(M^3, g)$ is isometric, up to constant rescaling, to a spherical space form $S^3/\Gamma$ with $\Gamma$ finite. In particular, if $M^3$ is simply connected, then $(M^3, g)$ is isometric to the round three-sphere $S^3$ up to scaling. On a fixed compact hyperbolic three-manifold, any two negatively curved harmonic critical metrics are isometric up to constant rescaling.
\end{corollary}

\begin{proof}
Every complete simply connected manifold of nonpositive sectional curvature is noncompact by Cartan-Hadamard; therefore a compact space form with finite fundamental group must have $\kappa > 0$. Up to rescaling $\kappa$ to $1$, its universal cover is isometric to the unit round sphere $S^3$, so $(M^3, g)$ is isometric to a quotient $S^3/\Gamma$ by a finite group of isometries acting freely. In the simply connected case $\Gamma = \{1\}$, yielding the round metric on $S^3$ up to scaling. For a compact hyperbolic three-manifold, normalizing both curvatures to $-1$ and applying Mostow rigidity~\cite{Mostow1968} yields the last assertion.
\end{proof}

\begin{corollary}[A variational formulation of the smooth Poincar\'e theorem]\label{cor:poincare}
Let $M^3$ be a connected closed simply connected smooth manifold. The following conditions are equivalent:
\begin{enumerate}
\item[(i)] $M^3$ is diffeomorphic to $S^3$;
\item[(ii)] $M^3$ admits a Riemannian metric $g$ that is critical for the Einstein-Hilbert functional with respect to all $h \in \mathcal V_g$;
\item[(iii)] $M^3$ admits a Riemannian metric of constant positive sectional curvature.
\end{enumerate}
Whenever $\mathrm{(ii)}$ holds, every harmonic critical metric on $M^3$ is isometric, up to a constant rescaling, to the round metric on $S^3$. Consequently, the universal assertion that every connected closed simply connected smooth three-manifold carries a harmonic critical metric is logically equivalent to the smooth three-dimensional Poincar\'e theorem.
\end{corollary}

\begin{proof}
A diffeomorphism to $S^3$ gives a metric of constant positive sectional curvature by pullback. Every such metric is Einstein and harmonic critical by Theorem~\ref{thm:rigidity}. Conversely, Corollary~\ref{cor:finite_pi1} shows that a harmonic critical metric on a simply connected closed three-manifold is isometric, up to scaling, to the standard spherical metric. This proves the equivalences and the metric rigidity assertion.
\end{proof}

\begin{remark}[Relation to Perelman's theory and logical scope]\label{rem:scope}
Perelman's entropy functionals depend on a metric $g$, an auxiliary potential $f$, and, for $\mathcal W$, a scale parameter $\tau$. The $\mathcal F$- and $\mathcal W$-functionals are associated with gradient steady and shrinking Ricci solitons, respectively, and yield monotonicity formulas for coupled evolutions~\cite{Perelman2002}. The Chen--Nagano approach instead retains $\mathcal S_g$ and restricts its admissible variations to $\mathcal V_g$. Its compact critical set includes Einstein metrics of all scalar-curvature signs.

The Hamilton--Perelman theory establishes the smooth Poincar\'e theorem from arbitrary initial metrics using Ricci flow with surgery and finite-time extinction~\cite{Perelman2003a,Perelman2003b}. Corollary~\ref{cor:poincare} identifies the corresponding variational existence condition; its metric rigidity follows from Corollary~\ref{cor:finite_pi1} and Ivey's classification~\cite{Ivey1993}.
\end{remark}

The general characterization in Theorem~\ref{thm:char} also has applications to smooth structures on higher-dimensional spheres. Recall that a smooth homotopy $n$-sphere is a closed smooth manifold homotopy equivalent to $S^n$. For $n\geq 5$, the group $\Theta_n$ of oriented homotopy spheres under connected sum, introduced by Kervaire and Milnor~\cite{KM63}, is trivial precisely when every smooth homotopy $n$-sphere is diffeomorphic to the standard sphere.

\begin{corollary}[Existence on homotopy spheres]\label{cor:homotopy_existence}
Let $M^n$ be a smooth homotopy sphere with $n\in\{5,6,12,56,61\}$. Then $M^n$ admits a harmonic critical metric $g$ of the Einstein-Hilbert functional of any prescribed positive volume. The metric can be chosen to have constant positive sectional curvature; it is then a shrinking gradient Ricci soliton and a stationary solution of the volume-normalized Ricci flow.
\end{corollary}

\begin{proof}
By the results of Kervaire and Milnor, Wang and Xu, and Behrens, Hill, Hopkins, and Mahowald~\cite{KM63,WX17,BHHM20}, there is a diffeomorphism $\varphi\colon M^n\to S^n$ in each of the indicated dimensions. Let $g_\kappa$ denote the standard spherical metric of constant sectional curvature $\kappa>0$. The pullback $g=\varphi^*g_\kappa$ satisfies
\[
\Ric_g=(n-1)\kappa g,\qquad s_g=\bar{s}_g=n(n-1)\kappa.
\]
Thus it is a gradient Ricci soliton with constant potential and $\lambda=(n-1)\kappa>0$. By Theorem~\ref{thm:char}, $g$ is harmonic critical. Moreover, $-2\Ric_g+(2/n)\bar{s}_g g=0$, so $g$ is stationary under the volume-normalized Ricci flow. Since $\Vol(M,g)=\kappa^{-n/2}\Vol(S^n,g_1)$, the curvature $\kappa$ can be chosen to realize any prescribed positive volume.
\end{proof}

\begin{remark}[Uniqueness of smooth structures on spheres]\label{rem:smooth_range}
Wang and Xu~\cite[Corollary 1.15]{WX17} and Behrens, Hill, Hopkins, and Mahowald~\cite[Corollary 1.3]{BHHM20} show that $5,6,12,56,61$ are exactly the dimensions in the range $5\leq n<140$ for which $\Theta_n$ is trivial. In particular, exotic spheres exist in dimension $126$~\cite[Theorem 12.6]{BHHM20}. In~\cite[Remark 1.16]{WX17}, dimension $126$ was given as a lower bound for the next possible dimension with a unique smooth structure. Wang and Xu conjectured that the five dimensions above are exhaustive among all $n\geq 5$~\cite[Conjecture 1.17]{WX17}. The dimensions in Corollary~\ref{cor:homotopy_existence} are therefore exactly those in the range $5\leq n<140$ in which every smooth homotopy sphere admits a harmonic critical metric of constant positive sectional curvature: such a metric on a simply connected closed manifold forces it to be diffeomorphic to the standard sphere.
\end{remark}

\begin{corollary}[A higher-dimensional variational rigidity criterion]\label{cor:weyl_rigidity}
Let $M^n$ be a connected closed simply connected smooth manifold of dimension $n\geq 4$, and let $W_g$ denote the Weyl tensor of a metric $g$. The following conditions are equivalent:
\begin{enumerate}
\item[(i)] $M^n$ is diffeomorphic to the standard sphere $S^n$;
\item[(ii)] $M^n$ admits a harmonic critical metric of the Einstein-Hilbert functional with $W_g\equiv 0$;
\item[(iii)] $M^n$ admits a locally conformally flat gradient Ricci soliton metric;
\item[(iv)] $M^n$ admits a metric of constant positive sectional curvature.
\end{enumerate}
Every metric satisfying the condition in \textup{(ii)} has constant positive sectional curvature and is isometric, up to constant rescaling, to the standard spherical metric.
\end{corollary}

\begin{proof}
The equivalence of \textup{(ii)} and \textup{(iii)} follows from Theorem~\ref{thm:char}. For a metric in \textup{(iii)}, local conformal flatness means that its Weyl tensor $W_g$ vanishes. If $\lambda\leq 0$, compactness implies that the soliton is Einstein with $\Ric_g=\lambda g$ by~\cite[Corollary 3.5]{ELM08}. Its sectional curvature is then the constant $\lambda/(n-1)\leq 0$, contrary to compactness and simple connectivity by the Cartan-Hadamard theorem. Hence $\lambda>0$. By~\cite[Proposition 3.8]{ELM08}, a compact shrinking Ricci soliton with vanishing Weyl tensor has constant positive sectional curvature. This proves \textup{(iv)} and the asserted metric rigidity. A complete simply connected manifold of constant positive sectional curvature is isometric to a suitably rescaled standard sphere, so \textup{(iv)} implies \textup{(i)}. Finally, pulling back a standard spherical metric by a diffeomorphism in \textup{(i)} yields a locally conformally flat Einstein metric, which is harmonic critical by Theorem~\ref{thm:char}.
\end{proof}

\begin{corollary}[A curvature obstruction on exotic spheres]\label{cor:exotic_weyl}
Let $\Sigma^n$ be an exotic smooth sphere of dimension $n\geq 5$. Then every harmonic critical metric $g$ of the Einstein-Hilbert functional on $\Sigma^n$ satisfies $W_g\not\equiv 0$.
\end{corollary}

\begin{proof}
If $W_g\equiv 0$, Corollary~\ref{cor:weyl_rigidity} implies that $\Sigma^n$ is diffeomorphic to $S^n$, contradicting the definition of an exotic sphere.
\end{proof}

\begin{remark}[Higher-dimensional nonuniqueness]\label{rem:bohm}
The local conformal flatness condition in Corollary~\ref{cor:weyl_rigidity} distinguishes spherical rigidity from harmonic criticality alone. B\"ohm~\cite{Bohm98} constructed infinite sequences of pairwise nonhomothetic inhomogeneous Einstein metrics on the standard spheres $S^5,\ldots,S^9$. By Theorem~\ref{thm:char}, these are harmonic critical metrics, and they are stationary under the volume-normalized Ricci flow. Thus even when the smooth structure is unique, as on $S^5$ and $S^6$, harmonic critical metrics need not have constant sectional curvature or be unique up to scaling and isometry.
\end{remark}

\begin{remark}[The Yamabe problem and local conformal flatness]\label{rem:yamabe_weyl}
In dimensions $n\geq4$, local conformal flatness together with constant scalar curvature does not imply constant sectional curvature. Indeed, the product $g=dt^2+g_{S^{n-1}}$ on $S^1\times S^{n-1}$, with the unit spherical metric, is locally conformally flat: on the cylindrical cover, $e^{2t}(dt^2+g_{S^{n-1}})$ is the Euclidean metric in polar coordinates. Its scalar curvature is $(n-1)(n-2)$, whereas the Ricci eigenvalues are $0$ and $n-2$ with multiplicities $1$ and $n-1$. In particular, $\Ric_g^0\ne0$. Every Yamabe representative in this conformal class remains locally conformally flat by conformal invariance of the vanishing Weyl tensor. It cannot remove the Einstein obstruction: the class has positive Yamabe constant, and a constant-positive-scalar-curvature Einstein representative would be a positive space form, contradicting $\pi_1(S^1\times S^{n-1})\cong\mathbb Z$.

Together with the inhomogeneous Einstein examples of the preceding remark, this illustrates the need for both conditions in Corollary~\ref{cor:weyl_rigidity}; compare the conformal obstruction in Remark~\ref{rem:conformal_B}.
\end{remark}

\begin{corollary}[A variational formulation of the Wang-Xu conjecture]\label{cor:wang_xu}
The conjecture of Wang and Xu~\cite[Conjecture 1.17]{WX17} is equivalent to the assertion that $5,6,12,56,61$ are the only dimensions $n\geq 5$ in which every smooth homotopy $n$-sphere admits a locally conformally flat harmonic critical metric of the Einstein-Hilbert functional. Within the range $5\leq n<140$, this variational assertion is true.
\end{corollary}

\begin{proof}
For each $n\geq 5$, Corollary~\ref{cor:weyl_rigidity} identifies the existence of a locally conformally flat harmonic critical metric on a smooth homotopy sphere with its diffeomorphism to the standard sphere. Consequently the universal existence assertion in a fixed dimension is equivalent to the triviality of $\Theta_n$. The equivalence with the Wang-Xu conjecture follows, and the assertion for $5\leq n<140$ is a consequence of Remark~\ref{rem:smooth_range}.
\end{proof}

\section{The Harmonic Traceless Ricci Flow and Curvature Identities}\label{sec:projected}

\subsection{Harmonic projection and stationary metrics}

The evolution introduced in Section~\ref{sec:intro} is
\begin{equation}\label{eq:HT}
 \partial_t g=-2\mathcal P_g(\Ric_g^0).
\end{equation}
\begin{lemma}\label{lem:projection}
Let $A_g=B_gB_g^*$ on one-forms. Then $A_g$ is nonnegative, self-adjoint and elliptic, with kernel the Killing one-forms. Its generalized inverse $A_g^\dagger$ is the inverse on the orthogonal complement of its kernel and zero on the kernel. For every smooth tensor $h$,
\begin{equation}\label{eq:projection}
 \mathcal P_g h=h-B_g^*A_g^\dagger B_g h-
 \frac{\int_M\tr_g h\,dv_g}{n\Vol_g}g.
\end{equation}
In particular, $\mathcal P_g(\Ric_g^0)=\Ric_g^0-B_g^*\theta_g$, where
\begin{equation}\label{eq:potential}
 A_g\theta_g=-\frac{n-2}{2n}ds_g.
\end{equation}
The potential is unique modulo Killing one-forms, and the tensor $B_g^*\theta_g$ is independent of its choice.
\end{lemma}
\begin{proof}
For the trace reversal $C_gh=h-\tfrac12(\tr_g h)g$ one has $B_g=\delta_gC_g$ and $B_g^*=C_g\delta_g^*$. The map $C_g$ is invertible for $n\geq3$. Commuting covariant derivatives gives
\[
 A_g=\tfrac12(\nabla^*\nabla-\Ric_g)+\tfrac{n-2}{4}d\delta_g.
\]
Here Ricci acts on one-forms. Its principal symbol is $|\xi|^2 I/2+(n-2)\xi\otimes\xi/4$, with the second term acting by contraction. The adjoint identity implies $\ker A_g=\ker B_g^*=\ker\delta_g^*$. Elliptic regularity and the estimate on the orthogonal complement of the kernel yield the closed orthogonal decomposition used in Theorem~\ref{thm:char}; since $B_g g=0$, this yields~\eqref{eq:projection}. The contracted Bianchi identity gives $B_g\Ric_g^0=-(n-2)ds_g/(2n)$, automatically in the image of $B_g$. This proves~\eqref{eq:potential} and the assertions about its solutions.
\end{proof}

\begin{theorem}[Stationarity and coincidence of velocities]\label{thm:stationary}
Every smooth solution of~\eqref{eq:HT} preserves volume and satisfies $B_g(\partial_t g)=0$. Its stationary metrics are precisely the Einstein metrics. At any smooth metric, the velocities of the harmonic traceless and volume-normalized Ricci flows agree if and only if $s_g$ is constant. Equivalently, if $X_g=\theta_g^\sharp$ for any solution of~\eqref{eq:potential}, the coincidence holds if and only if $\mathcal L_{X_g}s_g\geq0$ everywhere, or if and only if its integral is nonnegative.
\end{theorem}
\begin{proof}
The constraints follow from $\mathcal P_g(\Ric_g^0)\in\mathcal V_g$. Orthogonal projection and $H_g^0=\Ric_g^0$ give
\begin{equation}\label{eq:TH}
 \langle \mathcal P_g(\Ric_g^0),H_g\rangle_{L^2(g)}=\int_M|\Ric_g^0|^2\,dv_g.
\end{equation}
Thus $\mathcal P_g(\Ric_g^0)=0$ implies $\Ric_g^0=0$; the converse and Schur's lemma give stationarity. If $s_g$ is constant, $\mathcal P_g(\Ric_g^0)=H_g=\Ric_g^0$. Conversely, if $\mathcal P_g(\Ric_g^0)=H_g$, then~\eqref{eq:TH} and the orthogonal trace decomposition of $H_g$ give $\int_M(s_g-\bar s_g)^2\,dv_g=0$. Testing~\eqref{eq:potential} with $\theta_g$ gives the exact identity
\begin{equation}\label{eq:lie_scalar}
 \int_M\mathcal L_{X_g}s_g\,dv_g=-\frac{2n}{n-2}\|B_g^*\theta_g\|_{L^2(g)}^2.
\end{equation}
A nonnegative integral forces $B_g^*\theta_g=0$, hence $ds_g=0$ by~\eqref{eq:potential}. The converse is immediate. The identity is independent of the Killing ambiguity, since Killing fields annihilate scalar curvature.
\end{proof}

\subsection{Coincidence and proportionality of the two flows}

\begin{theorem}[Harmonic criticality and self-similar projected Ricci flows]\label{thm:selfsimilar}
Let $(M^n,g)$ be closed, $n\geq3$. The metric $g$ is harmonic critical for the Einstein--Hilbert functional if and only if
\begin{equation}\label{eq:timechange}
 \mathcal P_g(\Ric_g^0)=\frac{n-2}{n}H_g.
\end{equation}
If these conditions hold, let $f$ be its gradient Ricci soliton potential from Theorem~\ref{thm:char}. Then the harmonic traceless Ricci flow admits the eternal self-similar solution
\begin{equation}\label{eq:pullback_solution}
 g(t)=\varphi_t^*g,\qquad \frac{d}{dt}\varphi_t=\frac{n-2}{n}\nabla^g f\circ\varphi_t,
 \qquad \varphi_0=\mathrm{id}_M.
\end{equation}
This trajectory is precisely the volume-normalized Ricci trajectory through $g$ with time multiplied by $(n-2)/n$. It is stationary if and only if $g$ is Einstein. In particular, in dimension three all harmonic critical metrics are stationary for both flows.
\end{theorem}
\begin{proof}
Put $u=s_g-\bar s_g$. Since $\mathcal P_g H_g=H_g$ and $\mathcal P_g g=0$,
\[
 \mathcal P_g(ug)=n(H_g-\mathcal P_g(\Ric_g^0)).
\]
Writing $\Ein_g=\Ric_g-\tfrac12s_gg$ gives
\begin{equation}\label{eq:projected_einstein}
 \mathcal P_g\Ein_g=\frac n2 \mathcal P_g(\Ric_g^0)-\frac{n-2}{2}H_g.
\end{equation}
The restricted first variation vanishes precisely when $\mathcal P_g\Ein_g=0$. This proves~\eqref{eq:timechange}. By Theorem~\ref{thm:char}, $H_g=-\Hess_g f$. Since $\mathcal L_{\nabla^g f}g=2\Hess_g f$, equation~\eqref{eq:timechange} gives
\[
 \begin{aligned}
 -2\mathcal P_g(\Ric_g^0)&=-\frac{2(n-2)}{n}H_g
 =\frac{2(n-2)}{n}\Hess_g f\\
 &=\frac{n-2}{n}\mathcal L_{\nabla^g f}g.
 \end{aligned}
\]
The vector field $X=\frac{n-2}{n}\nabla^g f$ is complete on the closed manifold. Naturality of $B_g$, the $L^2$ product, and curvature implies
\[
 \mathcal P_{\varphi^*g}(\Ric_{\varphi^*g}^0)
 =\varphi^*\bigl(\mathcal P_g(\Ric_g^0)\bigr).
\]
Consequently,
\[
 \frac{d}{dt}\varphi_t^*g=\varphi_t^*(\mathcal L_Xg)
 =-2\mathcal P_{g(t)}(\Ric_{g(t)}^0),
\]
so~\eqref{eq:pullback_solution} solves the equation for every real $t$. The volume-normalized Ricci flow has initial velocity $-2H_g=2\Hess_g f=\mathcal L_{\nabla^g f}g$. If $\psi_\tau$ is generated by $\nabla^g f$, its trajectory is $\psi_\tau^*g$ by naturality and uniqueness of the normalized Ricci equation forward in time. The pullback family is defined for all real $\tau$, and $\varphi_t=\psi_{(n-2)t/n}$, which gives the asserted time change. Theorem~\ref{thm:stationary} gives the stationary characterization. The last statement follows from Theorem~\ref{thm:rigidity}.
\end{proof}
In higher dimensions, non-Einstein compact shrinking solitons furnish nonstationary trajectories of~\eqref{eq:pullback_solution}. The unnormalized Ricci flow has an additional scaling factor. The theorem characterizes the trajectories with the velocity proportionality~\eqref{eq:timechange}, not all possible self-similar trajectories of the projected equation.

\begin{corollary}[Joint variational and dynamical rigidity]\label{cor:six}
The five conditions of Theorem~\ref{thm:rigidity} on a closed three-manifold are also equivalent to stationarity for the harmonic traceless Ricci flow. On a closed simply connected manifold of dimension $n\geq4$, every locally conformally flat harmonic critical metric has positive constant sectional curvature and is stationary for both flows.
\end{corollary}
\begin{proof}
The first statement follows from Theorem~\ref{thm:stationary} and Theorem~\ref{thm:rigidity}; the second follows from Corollary~\ref{cor:weyl_rigidity} and the classification used in its proof.
\end{proof}

\subsection{Variational defect and velocity estimates}\label{sec:defect}
The two flows are linked quantitatively by the dual norm of the restricted first variation. Define
\[
 \begin{gathered}
 \mathcal N(g)=\sup_{0\ne h\in\mathcal V_g}\frac{|D\mathcal S_g(h)|}{\|h\|_{L^2(g)}},\\
 E(g)=\int_M|\Ric_g^0|^2\,dv_g,\qquad F(g)=\int_M(s_g-\bar s_g)^2\,dv_g,
 \end{gathered}
\]
where the supremum can be taken on smooth admissible tensors by~\eqref{eq:projection} and elliptic regularity. Thus $\mathcal N(g)=\|\mathcal P_g\Ein_g\|_{L^2(g)}$.
\begin{theorem}[Defect identity in arbitrary dimension]\label{thm:defect}
On a closed Riemannian manifold of dimension $n\geq3$,
\begin{equation}\label{eq:defectn}
 \mathcal N(g)^2=\frac{n^2}{4}\|\mathcal P_g(\Ric_g^0)\|_{L^2}^2-
 \frac{n^2-4}{4}E(g)+\frac{(n-2)^2}{4n}F(g).
\end{equation}
Moreover, $D\mathcal S_g(-2H_g)=2E(g)-(n-2)F(g)/n$. At constant scalar curvature,
\begin{equation}\label{eq:defect_csc}
 \mathcal N(g)^2=E(g)=\|\mathcal P_g(\Ric_g^0)\|_{L^2}^2=\tfrac14\|-2\mathcal P_g(\Ric_g^0)\|_{L^2}^2.
\end{equation}
At a harmonic critical metric one has
\[
 E(g)=\frac{n-2}{2n}F(g),\qquad \|\mathcal P_g(\Ric_g^0)\|_{L^2}^2=\frac{n-2}{n}E(g).
\]
\end{theorem}
\begin{proof}
Square~\eqref{eq:projected_einstein}, use~\eqref{eq:TH} and $\|H_g\|_{L^2}^2=E(g)+F(g)/n$. This proves~\eqref{eq:defectn}. Pairing~\eqref{eq:projected_einstein} with $2H_g$ gives the first-variation identity. If $F(g)=0$, then $\mathcal P_g(\Ric_g^0)=H_g=\Ric_g^0$. If $\mathcal N(g)=0$, the first-variation identity vanishes and~\eqref{eq:timechange} gives $\|\mathcal P_g(\Ric_g^0)\|^2=(n-2)\langle \mathcal P_g(\Ric_g^0),H_g\rangle/n$, proving the last assertions.
\end{proof}
\begin{proposition}[A uniform velocity estimate]\label{prop:bound}
If $\Ric_g\geq0$, then
\begin{equation}\label{eq:velbound}
 \frac{(n-2)^2}{n^2}E(g)\leq \|\mathcal P_g(\Ric_g^0)\|_{L^2(g)}^2\leq E(g).
\end{equation}
The estimate is independent of the dimension of the Killing kernel.
\end{proposition}
\begin{proof}
The almost-Schur inequality~\cite{DLT} of De Lellis and Topping gives
\[F(g)\leq\frac{4n(n-1)}{(n-2)^2}E(g).\] Indeed, solve $\Delta v=s_g-\bar s_g$ with zero mean, use $\delta_g\Ric_g^0=-(n-2)ds_g/(2n)$ and integrate by parts. The integrated Bochner formula gives $\| (\Hess_g v)^0\|_{L^2}^2\leq(n-1)\|\Delta v\|_{L^2}^2/n$, yielding the stated inequality by Cauchy--Schwarz. Consequently $\|H_g\|_{L^2}^2\leq n^2E(g)/(n-2)^2$. Apply Cauchy--Schwarz to~\eqref{eq:TH}; the upper bound follows from orthogonal projection.
\end{proof}

\subsection{Curvature evolution identities}

\begin{proposition}[Evolution of total scalar curvature]\label{prop:total_scalar}
Along any smooth harmonic traceless Ricci trajectory in dimension $n\geq3$,
\begin{equation}\label{eq:total_scalar}
 \frac{d}{dt}\mathcal S_{g(t)}=n\|\mathcal P_g(\Ric_g^0)\|_{L^2}^2-(n-2)E(g)
 =2E(g)-n\|B_g^*\theta_g\|_{L^2}^2.
\end{equation}
In particular, at a harmonic critical metric the derivative vanishes, and at a metric of constant scalar curvature it is $2E(g)$.
\end{proposition}
\begin{proof}
The first variation in the projected direction is
\[
 D\mathcal S_g(-2\mathcal P_g(\Ric_g^0))=2\langle \mathcal P_g\Ein_g,\mathcal P_g(\Ric_g^0)\rangle_{L^2(g)}.
\] Equations~\eqref{eq:projected_einstein} and~\eqref{eq:TH} give the first equality. Since $\Ric_g^0=\mathcal P_g(\Ric_g^0)+B_g^*\theta_g$ is an orthogonal decomposition, the second equality follows. The last assertions follow from Theorem~\ref{thm:defect}.
\end{proof}
On the closed $L^2$ realization of the admissible space, the traceless projection also gives a positive preconditioning of the normalized Ricci velocity. Indeed, the map $J_g^{\mathrm{tf}}: \mathcal V_g\to L^2(S_0^2T^*M)$, $h\mapsto h^0$, has adjoint equal to the restriction of $\mathcal P_g$ to traceless tensors. Thus $\mathcal P_g(\Ric_g^0)=(J_g^{\mathrm{tf}})^*J_g^{\mathrm{tf}}H_g$. The map is injective by the absence of nonzero pure-trace admissible directions (Remark~\ref{rem:conformal_B}). For a fixed metric it is bounded below, since $\delta_g h^0=-(n-2)d(\tr_g h)/(2n)$ and the mean-zero Poincar\'e estimate in $H^{-1}$ bounds the trace in $L^2$ by $\|h^0\|_{L^2}$. The evolution identity~\eqref{eq:total_scalar}, however, does not impose a universal sign on $d\mathcal S/dt$.

In the remainder of this subsection assume $n=3$. Put $u=s_g-\bar s_g$, $w=\divg_g X_g$, and use the curvature action $(\mathring R_g h)_{ij}=R_{ikjl}h^{kl}$, so that $\mathring R_gh=\kappa((\tr_g h)g-h)$ at a space form of curvature $\kappa$. The elliptic representation of the flow is
\begin{equation}\label{eq:ellipticflow}
 \partial_t g=-2\Ric_g+\left(\tfrac23s_g-w\right)g+\mathcal L_{X_g}g.
\end{equation}
Here $w$ is independent of the Killing ambiguity of $X_g$. Equation~\eqref{eq:lie_scalar} and integration by parts imply
\begin{equation}\label{eq:uw}
 \int_M uw\,dv_g=6\|B_g^*\theta_g\|_{L^2}^2,\qquad
 \tr_g \mathcal P_g(\Ric_g^0)=\tfrac12w,\qquad \partial_t dv_g=-\tfrac12w\,dv_g.
\end{equation}
\begin{proposition}[Scalar curvature and curvature variance]\label{prop:variance}
Along every smooth three-dimensional solution of~\eqref{eq:HT},
\begin{align}
 \partial_t s_g&=\tfrac12\Delta_g w+2\langle\Ric_g^0,\mathcal P_g(\Ric_g^0)\rangle_g+\tfrac13s_gw,\label{eq:scalar-evol}\\
 \frac{dF}{dt}&=-\int_M\langle du,dw\rangle\,dv_g+4\int_M u\langle\Ric_g^0,\mathcal P_g(\Ric_g^0)\rangle\,dv_g\notag\\
 &\quad+\tfrac23\bar s_g\int_M uw\,dv_g+\tfrac16\int_Mu^2w\,dv_g.\label{eq:variance-evol}
\end{align}
\end{proposition}
\begin{proof}
For a symmetric tensor $h$, $Ds_g(h)=-\Delta_g\tr_g h+\delta_g\delta_g h-\langle\Ric_g,h\rangle$. The condition $B_gh=0$ reduces the differential terms to $-\tfrac12\Delta_g\tr_g h$. Substitute $h=-2\mathcal P_g(\Ric_g^0)$ and use~\eqref{eq:uw}. Differentiating $F=\int_Mu^2\,dv_g$ and using $\int_Mu\,dv_g=0$ gives~\eqref{eq:variance-evol}, with integration by parts in the Laplacian term.
\end{proof}
The projection of $H_g=\Ric_g^0+ug/3$ gives $B_g^*\theta_g=-(I-\mathcal P_g)(ug/3)$ and hence $\|B_g^*\theta_g\|^2\leq F(g)/3$. By~\eqref{eq:total_scalar}, $d\mathcal S_g/dt\geq2E-F$. At a constant-scalar-curvature metric,~\eqref{eq:scalar-evol} reduces to $\partial_t s_g=2|\Ric_g^0|^2$, which need not be spatially constant. Initial constancy of scalar curvature does not suffice for coincidence of the flows on an interval.

\begin{proposition}[Evolution of the traceless Ricci energy]\label{prop:energy}
Along every smooth three-dimensional solution,
\begin{align}
 \frac{dE}{dt}={}&-2\int_M|\nabla\Ric_g^0|^2\,dv_g+4\int_M\langle\mathring R_g\Ric_g^0,\Ric_g^0\rangle\,dv_g\notag\\
 &+\tfrac12\int_Mw|\Ric_g^0|^2\,dv_g+\tfrac19\int_M|du|^2\,dv_g
 -\tfrac16\int_M\langle du,dw\rangle\,dv_g.\label{eq:energy-evol}
\end{align}
\end{proposition}
\begin{proof}
The integral $E$ is invariant under diffeomorphisms, so the Lie derivative in~\eqref{eq:ellipticflow} contributes zero. Under $\partial_tg=-2\Ric_g$ the standard Ricci evolution identities give
\[
 \frac{dE}{dt}=-2\int_M|\nabla\Ric_g^0|^2\,dv_g+4\int_M\langle\mathring R_g\Ric_g^0,\Ric_g^0\rangle\,dv_g+\tfrac13\int_Ms_g|\Ric_g^0|^2\,dv_g.
\]
Indeed subtract one third of the evolution of $s_g^2$ from that of $|\Ric_g|^2$, expand $\Ric_g=\Ric_g^0+s_gg/3$, and include the volume derivative $-s_gdv_g$. Under a conformal variation $vg$, the variation of the covariant traceless Ricci tensor is $-\tfrac12(\Hess_g v)^0$. The norm and volume contributions together equal $-v|\Ric_g^0|^2/2$. Integrating the Hessian term using $\delta_g\Ric_g^0=-ds_g/6$ gives
\[
 DE_g(vg)=\tfrac16\int_M\langle ds_g,dv\rangle\,dv_g-\tfrac12\int_Mv|\Ric_g^0|^2\,dv_g.
\]
Apply this with $v=2s_g/3-w$ and add the Ricci-flow contribution.
\end{proof}
\subsection{A combined curvature functional}
For the potential $\theta_g=X_g^\flat$, equation~\eqref{eq:potential} is equivalently
\[
 \Delta_g\theta_g+\tfrac12dw+\Ric_g(X_g,\cdot)=\tfrac13du.
\]
Taking the divergence, using $\Delta_H=-\Delta_g+\Ric_g$ on one-forms and the Hodge commutation identity, yields
\[
 \Delta_g u=\tfrac92\Delta_g w+6\divg_g(\Ric_g(X_g,\cdot)^\sharp).
\]
Let $p$ be the mean-zero solution of $\Delta_g p=\divg_g(\Ric_g(X_g,\cdot)^\sharp)$. Then $u=9w/2+6p$, and $\|dp\|_{L^2}\leq\|\Ric_g(X_g,\cdot)\|_{L^2}$ by integration by parts. These quantities are unchanged upon adding a Killing field to $X_g$, since a Killing field preserves scalar curvature and $\divg_g(\Ric_g(K,\cdot)^\sharp)=0$ by the contracted Bianchi identity and the Killing equation.
\begin{corollary}[Principal dissipation]\label{cor:combined}
The functional $\mathcal L(g)=E(g)+F(g)/2$ satisfies
\begin{align*}
 \frac{d\mathcal L}{dt}&=-2\int_M|\nabla\Ric_g^0|^2\,dv_g-\tfrac1{27}\int_M|ds_g|^2\,dv_g+\mathcal R(g,X_g),\\
 \mathcal R(g,X_g)&=4\int_M\langle\mathring R_g\Ric_g^0,\Ric_g^0\rangle\,dv_g+\tfrac12\int_Mw|\Ric_g^0|^2\,dv_g\\
 &\quad+2\int_Mu\langle\Ric_g^0,\mathcal P_g(\Ric_g^0)\rangle\,dv_g+2\bar s_g\|B_g^*\theta_g\|^2_{L^2}\\
 &\quad+\tfrac1{12}\int_Mu^2w\,dv_g+\tfrac89\int_M\langle du,dp\rangle\,dv_g.
\end{align*}
\end{corollary}
\begin{proof}
Add~\eqref{eq:energy-evol} to one half of~\eqref{eq:variance-evol}, substitute $dw=2du/9-4dp/3$, and use~\eqref{eq:uw} in the term containing $\bar s_g$.
\end{proof}
This identity separates the leading dissipative terms from the lower-order curvature terms and nonlocal potential. The stability argument does not require an unconditional sign of $d\mathcal L/dt$.

\subsection{The Ahlfors decomposition and the projected velocity}
The trace-free symmetrized gradient (Ahlfors operator) on one-forms is
\[
 S_g\alpha=\delta_g^*\alpha+\frac1n(\delta_g\alpha)g,
 \qquad \Delta_A=S_g^*S_g.
\]
On trace-free symmetric tensors $S_g^*=\delta_g$. The operator $\Delta_A$ is elliptic: its principal symbol is $|\xi|^2I/2+(n-2)\xi\otimes\xi/(2n)$, and its kernel consists of the metric duals of conformal Killing fields. We use the orthogonal decomposition of trace-free tensors into the image of $S_g$ and the divergence-free trace-free (TT) tensors (cf.~\cite{BergerEbin,Besse1987}).

\begin{theorem}[Ahlfors decomposition of the harmonic velocity and defect]\label{thm:ahlfors_velocity}
Let $(M^n,g)$ be connected and closed, $n\geq3$. Choose a smooth one-form $\alpha_g$ satisfying
\begin{equation}\label{eq:ahlfors_potential}
 \Delta_A\alpha_g=-\frac{n-2}{2n}ds_g,
 \qquad \Ric_g^0=\Ric_g^{\mathrm{TT}}+S_g\alpha_g,
\end{equation}
where $\Ric_g^{\mathrm{TT}}$ is the TT projection of $\Ric_g^0$. Let $\theta_g$ solve~\eqref{eq:potential}. Then
\begin{align}
 E(g)&=\|\Ric_g^{\mathrm{TT}}\|_{L^2}^2+\|S_g\alpha_g\|_{L^2}^2,\label{eq:ahlfors_E}\\
 \|\mathcal P_g(\Ric_g^0)\|_{L^2}^2
 &=\|\Ric_g^{\mathrm{TT}}\|_{L^2}^2+\|S_g(\alpha_g-\theta_g)\|_{L^2}^2\notag\\
 &\quad+\frac{(n-2)^2}{4n}\|\delta_g\theta_g\|_{L^2}^2,\label{eq:ahlfors_velocity}\\
 \mathcal N(g)^2&=\|\Ric_g^{\mathrm{TT}}\|_{L^2}^2
 +\frac{(n-2)^2}{4n^2}\|\mathcal P_g((s_g-\bar s_g+\delta_g\alpha_g)g)\|_{L^2}^2.\label{eq:ahlfors_defect}
\end{align}
In particular, $\|\Ric_g^{\mathrm{TT}}\|_{L^2}\leq\|\mathcal P_g(\Ric_g^0)\|_{L^2}$ and $\|\Ric_g^{\mathrm{TT}}\|_{L^2}\leq\mathcal N(g)$. All the displayed quantities are independent of the choices of potentials. Moreover, $S_g\alpha_g=0$ if and only if $s_g$ is constant.
\end{theorem}
\begin{proof}
The contracted Bianchi identity gives $\delta_g\Ric_g^0=-(n-2)ds_g/(2n)$. This right-hand side is orthogonal to $\ker S_g$, since $\langle \delta_g\Ric_g^0,\beta\rangle_{L^2}=\langle\Ric_g^0,S_g\beta\rangle_{L^2}$. Elliptic solvability gives~\eqref{eq:ahlfors_potential}, with $\alpha_g$ unique modulo $\ker S_g$. The remainder has zero trace and divergence and is orthogonal to $\operatorname{Im} S_g$. This gives~\eqref{eq:ahlfors_E}.

Set $c_n=(n-2)/(2n)$. From~\eqref{eq:Bg_adjoint}, $B_g^*\theta=S_g\theta+c_n(\delta_g\theta)g$. Hence
\[
 \|B_g^*\theta_g\|_{L^2}^2=\|S_g\theta_g\|_{L^2}^2+nc_n^2\|\delta_g\theta_g\|_{L^2}^2.
\]
Testing~\eqref{eq:ahlfors_potential} against $\theta_g$ and using~\eqref{eq:potential} yields
\[
 \langle S_g\alpha_g,S_g\theta_g\rangle_{L^2}
 =\langle A_g\theta_g,\theta_g\rangle_{L^2}=\|B_g^*\theta_g\|_{L^2}^2.
\]
Completing the square gives
\[
 \|S_g\alpha_g\|_{L^2}^2-\|B_g^*\theta_g\|_{L^2}^2
 =\|S_g(\alpha_g-\theta_g)\|_{L^2}^2+nc_n^2\|\delta_g\theta_g\|_{L^2}^2.
\]
Subtract the correction energy from~\eqref{eq:ahlfors_E} using the orthogonal projection~\eqref{eq:projection}; this proves~\eqref{eq:ahlfors_velocity}.

The TT tensor belongs to $\mathcal V_g$, and $\mathcal P_g B_g^*=0$. Writing $\Ein_g=\Ric_g^0-c_ns_gg$ gives
\[
 \mathcal P_g\Ein_g=\Ric_g^{\mathrm{TT}}-c_n\mathcal P_g((s_g-\bar s_g+\delta_g\alpha_g)g).
\]
The two terms are orthogonal because a TT tensor is trace-free and fixed by $\mathcal P_g$. This proves~\eqref{eq:ahlfors_defect}. If $\alpha_g$ is changed by a conformal Killing one-form $\beta$, then $c_n(\delta_g\beta)g=B_g^*\beta$ and its projection is zero. Changes of $\theta_g$ by Killing one-forms leave $S_g\theta_g$ and $\delta_g\theta_g$ unchanged. Finally,~\eqref{eq:ahlfors_potential} gives $S_g\alpha_g=0$ if and only if $ds_g=0$, since $n\geq3$ and $M$ is connected.
\end{proof}
The decomposition separates the TT contribution, which is common to the variational defect and the projected curvature, from contributions governed by the scalar curvature and the two elliptic potentials. In particular, for a metric of constant scalar curvature the two correction tensors vanish, and the curvature energy, squared variational defect, and squared norm of the projected curvature all reduce to the squared norm of the TT Ricci tensor, in agreement with~\eqref{eq:defect_csc}.

\section{Local Well-Posedness and the Rank-Changing Projection}\label{sec:analysis}
We derive the principal symbol, the smooth regularization, and the rank-independent estimate for the actual projection at symmetric metrics.

\subsection{The DeTurck symbol}
Fix a smooth background $b$ and set
\[W(g,b)^k=g^{ij}(\Gamma^k_{ij}(g)-\Gamma^k_{ij}(b)),\qquad Q(g;b)=-2\mathcal P_g(\Ric_g^0)+\mathcal L_{W(g,b)}g.\] At a metric without Killing fields the projection is smooth in Sobolev operator scales. More generally, let $\Pi_b$ be the fixed $L^2(b)$ projection onto $\ker B_b^*$ and regularize $A_g$ by $\widetilde A_g=A_g+\Pi_b$ near $b$. Define the regularized curvature tensor by $\widetilde{\mathcal R}_b(g)=\Ric_g^0-B_g^*\widetilde\theta_g$, where $\widetilde\theta_g=-\frac{n-2}{2n}\widetilde A_g^{-1}ds_g$. This inverse exists near $b$ by ellipticity and the inverse mapping theorem. The regularized gauged operator $\widetilde Q(g;b)=-2\widetilde{\mathcal R}_b(g)+\mathcal L_{W(g,b)}g$ is smooth as a map $H^m\to H^{m-2}$ for integers $m>n/2+3$.

\begin{theorem}[Normal ellipticity in arbitrary dimension]\label{thm:symbol}
For $n\geq3$, at a smooth metric where $A_g$ is invertible, the principal symbol of $DQ$ has eigenvalues
\begin{equation}\label{eq:symbol_values}
 -|\xi|^2\quad\text{and}\quad -\frac{(n-2)^2}{n^2}|\xi|^2,
\end{equation}
with multiplicities $n(n+1)/2-1$ and $1$, respectively. The same symbol holds for $D\widetilde Q$ near any fixed smooth background $b$. It admits a uniformly positive definite degree-zero symmetrizer.
\end{theorem}
\begin{proof}
Put $e=\xi/|\xi|$, $\ell_\xi(h)=\tr_g h-h(e^\sharp,e^\sharp)$ and $k_\xi=g+(n-2)e\otimes e$. With $\nabla\mapsto i\xi$, the scalar curvature differential has symbol $|\xi|^2\ell_\xi(h)$, while $\sigma_\xi(A_g)$ acts on the longitudinal line by $n|\xi|^2/4$. Differentiating~\eqref{eq:potential}, the second-order part of $D(2B_g^*\theta_g)$ comes only from the variation of $ds_g$: the variations of $A_g$ acting on a fixed potential, followed by $B_g^*A_g^{-1}$, have order at most one. Since $\sigma_\xi(B_g^*)\eta=i(\xi\otimes\eta+\eta\otimes\xi-\langle\xi,\eta\rangle g)/2$, the correction symbol is
\[
 \frac{4(n-2)}{n^2}|\xi|^2\ell_\xi(h)
       (e\otimes e-\tfrac12g).
\]
The Ricci--DeTurck part contributes $-|\xi|^2h+(2/n)|\xi|^2\ell_\xi(h)g$. Addition yields
\[
 \sigma_\xi(DQ)h=-|\xi|^2h+\frac4{n^2}|\xi|^2\ell_\xi(h)k_\xi.
\]
Since $\ell_\xi(k_\xi)=n-1$, $R_\xi h=\ell_\xi(h)k_\xi/(n-1)$ is a projection. The symbol is $-|\xi|^2(I-4(n-1)R_\xi/n^2)$. The inner product obtained by declaring the two ranges of $R_\xi$ and $I-R_\xi$ orthogonal, with their inherited norms, is a uniformly equivalent positive symmetrizer on unit covectors. The finite-rank smoothing term $\Pi_b$ leaves the principal symbol unchanged. This gives~\eqref{eq:symbol_values} and normal ellipticity.
\end{proof}
For comparison, deleting the elliptic correction from the Ricci--DeTurck symbol above gives $-|\xi|^2 h+(2/n)|\xi|^2\ell_\xi(h)g$. On the pure-trace line its eigenvalue is $(n-2)|\xi|^2/n$. At an Einstein metric in a smooth elliptic regime, the principal symbol of the linearized restricted ascending Einstein--Hilbert direction is the negative of the symbol projection of the variation of the Einstein tensor (one may first subtract its constant multiple of $g$, which is annihilated by $\mathcal P_g$). On the symbol kernel of $B_g$, the Ricci variation has principal symbol $|\xi|^2h/2$ by the classical symbol identity recalled in Remark~\ref{rem:history}. For the scalar mode $k_\xi$ one has $\ell_\xi(k_\xi)=n-1$, and the orthogonal symbol projection sends $g$ to $2k_\xi/n$. The scalar principal eigenvalue of that ascending direction is therefore $(n-2)|\xi|^2/(2n)$. These comparisons explain the choice of the projected traceless Ricci tensor.

In dimension three the second eigenvalue is $-|\xi|^2/9$. Normal ellipticity does not imply smooth dependence of the original projection at metrics where the Killing kernel changes dimension.

\subsection{Local existence and spatial regularity}
From this point onward we specialize to dimension $n=3$, for which the Sobolev regularity threshold $m>n/2+3$ becomes $m\geq6$ for integer $m$.
\begin{theorem}[Short-time existence in regular elliptic classes]\label{thm:local}
Let $b$ be a closed three-dimensional metric, and let $G$ be a compact subgroup of its isometry group such that $(\ker B_b^*)^G=\{0\}$. Then the original flow~\eqref{eq:HT} admits a smooth short-time solution for every smooth $G$-invariant initial metric in a sufficiently small $H^m(b)$ neighborhood of $b$, $m\geq6$, unique among smooth $G$-invariant solutions. In particular, if $b$ has no nonzero Killing fields, no symmetry restriction is needed.
\end{theorem}
\begin{proof}
On the invariant class, $\widetilde A_g^{-1}ds_g$ is invariant by uniqueness of the regularized elliptic problem, and its $\Pi_b$ component is zero by hypothesis. Thus $\widetilde{\mathcal R}_b(g)=\mathcal P_g(\Ric_g^0)$ there. For $m\geq6$, the regularized map is smooth from the open set of positive metrics in $H^m$ to $H^{m-2}$, by smooth dependence of the coefficients and of the inverse $\widetilde A_g:H^{m-1}\to H^{m-3}$. Its linearization is a classical normally elliptic pseudodifferential operator of order two. Parameter-dependent elliptic estimates give sectoriality with domain $H^m$ on $H^{m-2}$. The time-H\"older maximal-regularity framework of~\cite{PSZ,Lunardi} then gives local existence and uniqueness for the gauged equation. Equivariance preserves $G$-invariance. For smooth initial data, spatial and temporal regularity follow by the parameter argument in Lemma~\ref{lem:smoothing} below. The ODE for the diffeomorphisms generated by $-W$ removes the DeTurck term. Conversely the harmonic map heat flow into the fixed background brings any smooth solution into this gauge for short time. This gives geometric uniqueness in the stated class.
\end{proof}

\begin{lemma}[Spatial regularity and exponential convergence]\label{lem:smoothing}
For the regularized gauged equation in the above Sobolev setting, solutions are smooth for positive time. If a solution converges exponentially in $H^m$ to a smooth equilibrium $b_*$ in the regularization neighborhood, then it converges exponentially in $H^{m+j}$ for every integer $j\geq0$ for $t\geq1$. The conclusions hold also for a smooth finite-dimensional moving background, as used in Section~\ref{sec:stability}.
\end{lemma}
\begin{proof}
We use the maximal-regularity framework in time-H\"older spaces~\cite{PSZ,Lunardi}. For $E_1=H^m$, $E_0=H^{m-2}$ and $0<\rho<1$, the forcing space controls $\sup_{0<2a\leq T}a^\rho[f]_{C^\rho([a,2a];E_0)}$, with the little-H\"older condition at zero, together with bounded uniform continuity in $E_0$. The solution space controls the analogous norms of the solution in $E_1$ and its time derivative in $E_0$; its trace space is $E_1$. Analytic semigroup generation gives the corresponding linear solution operator. Normal ellipticity and parameter-dependent pseudodifferential elliptic estimates yield the sectorial realization in this pair (compare the mixed-order framework of~\cite{DenkSeiler}).

Let $v(t)=g(t)-b_*$, let $\Phi_a$ be the flow of a smooth vector field $Y$, and choose a smooth time cutoff $\chi$ on $[0,\ell]$ with $\chi(0)=0$, $\chi(\ell)=1$. On a short interval starting at $t_0$ conjugate the deviation equation by the pullback $v_a(\tau)=\Phi_{a\chi(\tau)}^*v(t_0+\tau)$. The transformed equation transports the background metrics and the finite-rank projection $\Pi_b$, and adds $a\chi'(\tau)\mathcal L_Yv_a$. The transported finite-rank projection is smooth in the parameters, since it has a finite smooth basis. The coefficient maps and elliptic inverses are smooth in these parameters in the same fixed Sobolev scales; there is no need to differentiate a general pullback as an operator on $H^m$. For a moving background the transported finite-dimensional orbit and its defining orthogonality equations depend smoothly by the implicit function theorem.

The derivative of the transformed equation and initial trace with respect to the unknown is an isomorphism at a stationary solution by linear maximal regularity, and remains so in a sufficiently small neighborhood. On a local interval about a general solution the same argument applies after shortening the interval and freezing the linearization at its initial value. The implicit function theorem gives smooth dependence on $a$ and the initial datum. Differentiating at $\tau=\ell$ yields successive Lie derivatives in $H^m$. Near an equilibrium the transformed zero deviation is identically zero for every parameter, so bounded derivatives of the solution map give
\[
 \|\mathcal L_Y^j v(t_0+\ell)\|_{H^m}\leq C_j\|v(t_0)\|_{H^m}.
\]
Compositions of these parameterized flows yield mixed derivatives. Finitely many smooth vector fields spanning every tangent space give the corresponding $H^{m+j}$ estimate. If the deviation converges exponentially, the interval length and constants can be fixed uniformly for large $t_0$, proving the higher-order exponential bounds. For smooth initial data the same solution-map argument with a time-independent pullback and smoothly transported initial datum gives regularity up to time zero. Time derivatives follow from the equation in the successive spatial norms.
\end{proof}

\subsection{Cancellation across changes of rank}
We next record the estimate which does not assume a constant dimension of the Killing kernel. Fix a three-dimensional space form $b$ of curvature $\kappa$, and put $J_bh=D(\Ric^0)_b(h)$. All norms below are measured with $b$. We use the nonnegative Hodge Laplacian $\Delta_H=d\delta+\delta d$ and the Lichnerowicz Laplacian $\Delta_L h=-\Delta_b h+\Ric_b\circ h+h\circ\Ric_b-2\mathring R_b h$.
\begin{theorem}[Rank-independent quadratic remainder]\label{thm:rank}
There are positive constants $c,C$ depending on $b$ with the following property. For every smooth metric $g=b+h$ with $\delta_b h=0$ and $\|h\|_{C^1}<c$,
\begin{equation}\label{eq:rank}
 \|\mathcal P_{b+h}(\Ric_{b+h}^0)-\mathcal P_bJ_bh\|_{L^2}
 \leq C\|h\|_{C^1}\|h\|_{H^2}.
\end{equation}
In particular the map on the divergence-free affine slice is Fr\'echet differentiable at $b$ from $H^m$ to $L^2$ for integers $m\geq5$, even when the Killing kernel changes dimension.
\end{theorem}
\begin{proof}
Write $\mathfrak k_b$ for the Killing vector fields of $b$ and $\mathscr D_g X=B_g^*(X^{\flat_g})=\tfrac12 C_g\mathcal L_Xg$. On the fixed $L^2(b)$ orthogonal complement of $\mathfrak k_b$ in $H^1$, ellipticity of $\mathscr D_b$ gives $\|X\|_{H^1}\leq C\|\mathscr D_b X\|_{L^2}$; the estimate persists for $\mathscr D_g$ when $g$ is $C^1$-close. Denote by $\widehat{\mathcal P}_g$ the $L^2(g)$ projection onto the orthogonal complement of $\mathbb Rg+\mathscr D_g(\mathfrak k_b^\perp\cap H^1)$. Solving the coercive variational problem $\langle \mathscr D_g X,\mathscr D_g Y\rangle_g=\langle z,\mathscr D_g Y\rangle_g$ on this fixed complement and subtracting the equations at $b$ and $g$ gives
\begin{equation}\label{eq:regproj}
 \|\widehat{\mathcal P}_g-\mathcal P_b\|_{L^2\to L^2}\leq C\|h\|_{C^1}.
\end{equation}
The omitted finite-dimensional subspace is $U_g=\widehat{\mathcal P}_g\mathscr D_g(\mathfrak k_b)$. Orthogonality gives $\mathcal P_g=\widehat{\mathcal P}_g-\Pi_{U_g}$, where $\Pi_{U_g}$ is the $L^2(g)$ orthogonal projection. It is not assumed to be continuous.

The essential cancellation is
\begin{equation}\label{eq:cancellation}
 \langle J_bh,\mathcal P_bC_b\mathcal L_Kh\rangle_b=0,
 \qquad K\in\mathfrak k_b.
\end{equation}
Indeed $C_b\mathcal P_bJ_b$ is formally self-adjoint. It annihilates Lie derivatives by naturality of $\Ric^0$ and has divergence-free image since $\delta_bC_b\mathcal P_b=0$. The York decomposition~\cite{BergerEbin,Besse1987} writes a tensor as a sum of a TT-tensor, a Lie derivative, and a conformal tensor $ub$. On TT-tensors $J_b=(\Delta_L-4\kappa)/2$, which preserves the TT-subspace and is self-adjoint. For $-\Delta_bu=\nu u$, $\nu>0$, one has $J_b(ub)=-(\Hess_bu)^0/2$, $Ds_b(ub)=2(\nu-3\kappa)u$ and $A_bdu=(3\nu/4-2\kappa)du$. The coefficient is positive (use the Lichnerowicz bound in positive curvature). Differentiating the Bianchi identity and using~\eqref{eq:projection} gives
\[
 \mathcal P_bJ_b(ub)=-\tfrac12(\Hess_bu)^0+
 B_b^*d\left(\frac{4(\nu-3\kappa)}{9\nu-24\kappa}u\right).
\]
It follows that $\langle C_b\mathcal P_bJ_b(ub),vb\rangle_b=-\nu(\nu-3\kappa)\langle u,v\rangle_b/(9\nu-24\kappa)$. The scalar multiplier is real, constants are annihilated, and the cross terms with TT-tensors vanish. This proves self-adjointness on all tensors. Isometry equivariance makes the operator commute with $\mathcal L_K$, which is skew-adjoint for the fixed $L^2(b)$ product. This proves~\eqref{eq:cancellation}.

Taylor expansion of curvature gives $\|\Ric_g^0-J_bh\|_{L^2}\leq C\|h\|_{C^1}\|h\|_{H^2}$, since the highest derivatives enter affinely. Together with~\eqref{eq:regproj} this proves~\eqref{eq:rank} with $\widehat{\mathcal P}_g$ in place of $\mathcal P_g$. For $K\in\mathfrak k_b$, write $v_K=\mathcal L_Kh$. This tensor is divergence-free and has zero integral trace. Since $C_b$ is invertible and $v_K$ is orthogonal to $\operatorname{Im}\delta_b^*+\mathbb Rb$, the distance interpretation of $\mathcal P_b$ gives
\[
 \|\mathcal P_b C_bv_K\|_{L^2}\geq c_0\|v_K\|_{L^2}.
\]
By~\eqref{eq:regproj}, the same lower bound with a smaller constant holds for $\widehat{\mathcal P}_g C_gv_K$. As $\mathcal L_Kb=0$, the tensors $\widehat{\mathcal P}_gC_gv_K/2$ range over $U_g$. Taylor expansion,~\eqref{eq:regproj} and~\eqref{eq:cancellation} give
\[
 |\langle\Ric_g^0,\widehat{\mathcal P}_gC_gv_K\rangle_g|
 \leq C\|h\|_{C^1}\|h\|_{H^2}\|v_K\|_{L^2}.
\]
Taking the supremum over unit vectors in $U_g$ using the lower bound controls $\|\Pi_{U_g}\Ric_g^0\|_{L^2}$ by the same quadratic remainder. This proves~\eqref{eq:rank}. The estimates extend to $H^m$ by the weak coercive construction and Sobolev multiplication, yielding the asserted differentiability.
\end{proof}
The estimate concerns the actual projected curvature; the distinction from full projection regularity is illustrated next.
\begin{remark}[Discontinuity of the full projection]
On a round three-sphere the map $g\mapsto\mathcal P_g$ on arbitrary tensors need not be continuous in operator norm. Let $K$ be a Killing field of $b$, let $u$ be a second spherical harmonic with $K(u)\not\equiv0$, and put $g_t=e^{tu}b$. Since $\mathcal L_Kg_t=tK(u)g_t$, one has $B_{g_t}^*(K^{\flat_{g_t}})=-tK(u)g_t/4$. Thus $\mathcal P_{g_t}(K(u)g_t)=0$ for $t\ne0$. At $b$, $\mathcal P_b(K(u)b)\ne0$: the tensor has zero integral trace, and if it were in $\operatorname{Im}B_b^*$, invertibility of $C_b$ would imply that $K(u)$ is proportional to the conformal Killing factor of a vector field. Such a factor is a first harmonic, because the scalar curvature is constant and $Ds_b(vb)=2(-\Delta_b-3\kappa)v$. But $K(u)$ is a nonzero second harmonic. The boundedness of the orthogonal projections in the uniformly equivalent $L^2$ norms and the convergence $K(u)g_t\to K(u)b$ now show the failure of continuity. This illustrates why Theorem~\ref{thm:rank} concerns the projected curvature rather than the full projection.
\end{remark}

\subsection{Directional asymptotics and the small Killing eigenvalues}
\begin{corollary}\label{cor:direction}
For a fixed smooth tensor $h$ with $\delta_bh=0$ and $g_\varepsilon=b+\varepsilon h$, one has, for every fixed $r\geq0$,
\[
 \mathcal P_{g_\varepsilon}(\Ric_{g_\varepsilon}^0)=\varepsilon\mathcal P_bJ_bh+O_h(\varepsilon^2)\quad\text{in }H^r.
\]
\end{corollary}
\begin{proof}
Write $\mathfrak k_h=\{K\in\mathfrak k_b:\mathcal L_Kh=0\}$. Its elements remain Killing for $g_\varepsilon$. On a fixed complement of $\mathfrak k_h$, the map $K\mapsto\mathcal P_bC_b\mathcal L_Kh$ is injective by the lower bound in the proof of Theorem~\ref{thm:rank}. A basis of this complement yields vectors $\widehat{\mathcal P}_{g_\varepsilon}C_{g_\varepsilon}\mathcal L_Kh$, linearly independent also at $\varepsilon=0$. They depend smoothly in every $H^r$: the coercive problem defining $\widehat P$ can be solved on the fixed complement by a finite-dimensional Lagrange multiplier and elliptic inversion on the chosen Sobolev scales. For $\varepsilon\ne0$ these vectors span $U_{g_\varepsilon}$. Their Gram matrix is invertible up to $\varepsilon=0$. By~\eqref{eq:cancellation}, $J_bh$ is orthogonal to the limiting subspace; hence projecting $\Ric^0_{g_\varepsilon}=\varepsilon J_bh+O_h(\varepsilon^2)$ onto these vectors contributes $O_h(\varepsilon^2)$ in every fixed $H^r$. Smoothness of the regular part completes the proof.
\end{proof}
Call a fixed smooth direction $h$ nondegenerate for the Killing kernel if the linear map $K\mapsto Z_hK=\tfrac12\mathcal P_bC_b\mathcal L_Kh$ is injective on $\mathfrak k_b$. The small eigenvalues of $A_{g_\varepsilon}$ then have expansions $\lambda_a(\varepsilon)=\varepsilon^2\mu_a+O(\varepsilon^3)$, where the $\mu_a>0$ are the eigenvalues of the Gram matrix of $Z_h$ in an orthonormal Killing basis. Indeed analytic perturbation theory~\cite{Kato}, after identifying the varying Hilbert products, gives analytic eigenbranches and eigenforms. If $\eta_a(0)=K_a^{\flat_b}$, then $\lambda_a'(0)=0$ by nonnegativity on both sides. The derivative of the eigenvalue equation places the first-order coefficient of $B_{g_\varepsilon}^*\eta_a(\varepsilon)$ in $\ker B_b$; it also has zero mean trace by adjointness. Differentiating $B_g^*\eta=\tfrac12C_g\mathcal L_{\eta^{\sharp_g}}g$ and projecting onto $\mathcal V_b$ gives
\[
 B_{g_\varepsilon}^*\eta_a(\varepsilon)=\varepsilon Z_hK_a+O(\varepsilon^2).
\]
Taking pairwise inner products proves the Gram-matrix assertion. The cancellation~\eqref{eq:cancellation} gives
\[
 \langle\Ric^0_{g_\varepsilon},B_{g_\varepsilon}^*\eta_a(\varepsilon)\rangle_{g_\varepsilon}=O(\varepsilon^3).
\]
The coefficient of the elliptic potential in such a small eigendirection is therefore $O(\varepsilon)$, and its contribution to the projected curvature is $O(\varepsilon^2)$, despite an inverse of order $\varepsilon^{-2}$. The expansion of Corollary~\ref{cor:direction} holds also for fixed nondegenerate directions without the slice assumption. These directional statements are not uniform two-point Lipschitz estimates in $H^{m-2}$; the finite-rank correction can have large higher Sobolev norms even when its $L^2$ norm is bounded.

\section{Spectral and Nonlinear Stability of Space Forms}\label{sec:stability}

\subsection{The space-form spectrum}
Fix a three-dimensional space form $b$ with sectional curvature $\kappa$. Here $\Delta=\Delta_b$ and the Hodge and Lichnerowicz Laplacians have the conventions of Section~\ref{sec:analysis}. We denote the linearization of the regularized DeTurck equation at $b$ by $\mathscr A_b$ to distinguish it from the one-form operator $A_b$.

\begin{theorem}[Space-form spectrum]\label{thm:spectrum}
The linearization $\mathscr A_b$, realized in $H^{m-2}$ with domain $H^m$, has the following invariant sectors.
\begin{enumerate}
\item On TT-tensors it is $\Delta-2\kappa I$. Its quadratic form is bounded above by $-2\kappa\|h\|^2$ for $\kappa>0$, and by $\kappa\|h\|^2$ for $\kappa<0$. For $\kappa=0$ its kernel consists of parallel TT-tensors.
\item A nonzero tensor $\delta_b^*\theta$ with $\delta_b\theta=0$ and $\Delta_H\theta=\lambda\theta$ has eigenvalue $4\kappa-\lambda<0$.
\item For $-\Delta u=\nu u$, $\nu>0$, the block spanned by $\Hess_bu$ and $ub$, when two-dimensional, has eigenvalues
\begin{equation}\label{eq:scalar_spectrum}
 4\kappa-\nu,\qquad -\frac{\nu(\nu-4\kappa)}{9\nu-24\kappa}.
\end{equation}
The exceptional one-dimensional block $\nu=3\kappa>0$ occurs on the standard sphere and has eigenvalue $+\kappa$.
\item Constant multiples of $b$ are zero modes. The sectors above exhaust the spectrum.
\end{enumerate}
\end{theorem}
\begin{proof}
At $b$, $ds_b=0$ and $\Ric_b^0=0$, so the derivative of the inverse elliptic operator contributes zero. The derivative of the potential is exact and orthogonal to the Killing kernel. The formula for the linearization is consequently
\begin{equation}\label{eq:lin}
 \mathscr A_bh=-2\mathcal P_bJ_bh-\mathcal L_{(B_bh)^\sharp}b.
\end{equation}
Equivalently, writing $\overline{Ds_b(h)}$ for the mean at $b$,
\begin{align*}
 \mathscr A_bh&=-\Delta_Lh+4\kappa h+\tfrac23 Ds_b(h)b+2B_b^*d\psi,\\
 (-\tfrac34\Delta-2\kappa)\psi&=-\tfrac16(Ds_b(h)-\overline{Ds_b(h)}),\qquad \int_M\psi\,dv_b=0.
\end{align*}
Here $A_b=\tfrac12(\Delta_H-4\kappa)+\tfrac14d\delta_b$, so the equation for $\psi$ follows from the Hodge commutation formula. The mean-zero scalar operator is invertible by the first-eigenvalue bound for positive Ricci curvature and directly for $\kappa\leq0$.

On TT-tensors $B_bh=0$ and $Ds_b(h)=0$, giving $\mathscr A_bh=\Delta h-2\kappa h$. For negative curvature, integration by parts and commutation of derivatives give the identity
\[
 \tfrac12\int_M|\nabla_i h_{jk}-\nabla_j h_{ik}|^2\,dv_b
 =\int_M |\nabla h|^2\,dv_b+3\kappa\int_M|h|^2\,dv_b.
\]
Hence $\|\nabla h\|^2\geq-3\kappa\|h\|^2$. The remaining TT estimates follow by integration by parts. For a Lie derivative $\mathcal L_Yb$, naturality gives $J_b(\mathcal L_Yb)=0$ and the DeTurck term gives $\mathcal L_{\Delta Y+2\kappa Y}b$. On coclosed one-forms, $\langle(\Delta_H-4\kappa)\theta,\theta\rangle=2\|\delta_b^*\theta\|^2$, proving strict negativity for nonzero tensors in this sector.

The Hessian is a Lie derivative divided by two, hence $\mathscr A_b\Hess_bu=(4\kappa-\nu)\Hess_bu$. For $h=ub$ the scalar differential is $2(\nu-3\kappa)u$ and $\psi=-4(\nu-3\kappa)u/(9\nu-24\kappa)$. Substitution gives
\[
 \mathscr A_b(ub)=-\frac{8(\nu-3\kappa)}{9\nu-24\kappa}\Hess_bu
 -\frac{\nu(\nu-4\kappa)}{9\nu-24\kappa}ub.
\]
The matrix is triangular, with eigenvalues~\eqref{eq:scalar_spectrum}. The Hessian is proportional to $ub$ only in the exceptional case $\Hess_bu=-\kappa ub$, $\nu=3\kappa>0$, by the divergence identity. Obata's theorem~\cite{Obata} identifies the standard sphere; substitution gives the single eigenvalue $\kappa$. Constant scalings have zero linearization. The trace-free Killing decomposition of traceless tensors and Hodge decomposition of one-forms give TT, coclosed, and trace-free Hessian sectors; adjoining pure traces gives the scalar blocks used above. The identities $\delta_b\Delta_L=\Delta_H\delta_b$ and $\Delta_L\delta_b^*=\delta_b^*\Delta_H$ on a space form give invariance. Completeness of the elliptic eigenbases and compact resolvent of $\mathscr A_b$ complete the spectral description.
\end{proof}
For $\kappa<0$ the nonzero spectrum is bounded above by $-\min\{|\kappa|,\nu_1/9\}$, where $\nu_1$ is the first nonzero scalar eigenvalue. For $\kappa=0$ the kernel is the space of parallel tensors and the remaining spectrum is separated from zero. For $\kappa>0$, the scalar spectrum is contained in $\{l(l+2)\kappa:l=0,1,\ldots\}$ by lifting to the spherical universal cover. The first harmonics do not descend to a nontrivial free quotient: an invariant nonzero linear function would give a common fixed point of the deck group. Thus all nonconstant modes are negative except for the four first harmonics on the sphere itself; these are pure diffeomorphism directions.

\subsection{Normal stability of the original flow}

\begin{theorem}[Nonlinear stability in regular elliptic classes]\label{thm:stability}
Let $b$ be a closed three-dimensional space form of curvature $\kappa$, and let $G$ be a compact subgroup of its isometry group. Assume $(\ker B_b^*)^G=\{0\}$ and, if $\kappa>0$, assume $\{u:-\Delta_bu=3\kappa u\}^G=\{0\}$. For every integer $m\geq6$, all sufficiently small smooth $G$-invariant $H^m(b)$ perturbations of $b$ of the same volume yield global solutions of~\eqref{eq:HT}, unique in the smooth invariant class, converging exponentially in every $C^r$ norm to a metric of sectional curvature $\kappa$. For $\kappa\ne0$ the limit is a diffeomorphic pullback of $b$; for $\kappa=0$ it is a pullback of a parallel positive definite tensor of the same volume. In negative curvature there is no symmetry restriction.
\end{theorem}
\begin{proof}
The regularized equation agrees with the actual gauged equation in the invariant class, as in Theorem~\ref{thm:local}. The spectral sectors of Theorem~\ref{thm:spectrum} restrict to the invariant spaces by group averaging; the hypotheses remove the exceptional modes. In nonzero curvature the kernel is $\mathbb Rb$, tangent to the family of equilibria $cb$, $c>0$. Volume preservation implies $\int_M\tr_b\mathscr A_bh\,dv_b=0$, so there are no generalized zero eigenvectors. For $\kappa=0$ the kernel consists of invariant parallel tensors; these generate an open family of parallel flat metrics. Pairing the linearization with a parallel tensor gives zero by integration by parts, proving semisimplicity also in this case. The range equation and the implicit function theorem show that each displayed family exhausts nearby equilibria, since its tangent space is precisely the kernel and the linearization is invertible on its spectral complement.

The normal-stability theorem of Pr\"uss, Simonett and Zacher~\cite{PSZ} applies in the maximal-regularity setting of Theorem~\ref{thm:local}: the map is smooth, the equilibria form a manifold tangent to the semisimple kernel, and the remaining spectrum is strictly stable. Thus the gauged solution exists globally and converges exponentially in $H^m$. Parabolic regularity (Lemma~\ref{lem:smoothing}) gives exponential convergence in every higher norm for smooth data. The volume condition fixes the nonflat scale. The DeTurck vector field converges exponentially to zero in every $C^r$ norm, since the limiting gauged metric is parallel for $b$ or a constant multiple of $b$. Its time integrals are finite; the diffeomorphism ODE and its successive differentiated equations give convergence to a smooth limiting diffeomorphism, with the same exponential estimates. Pulling back gives the asserted geometric solution and limit. Global uniqueness follows by a continuation argument based on short-time uniqueness. Let $g_1$ be the constructed geometric solution and $g_2$ any smooth $G$-invariant solution with the same initial metric. On any compact common time interval $[0,L]$, consider the set of times $t$ for which $g_1(s)=g_2(s)$ for all $0\leq s\leq t$. It is nonempty and closed. At a time $t_0$ in this set, apply the fixed pullback by the inverse of the $G$-equivariant DeTurck diffeomorphism at $t_0$ to both solutions. Their common initial metric at $t_0$ is then the gauged metric, which remains in the regularization neighborhood of $b$. The local uniqueness argument of Theorem~\ref{thm:local}, with the harmonic map heat flow restarted at $t_0$ from the identity, extends equality to a right neighborhood of $t_0$. Taking the supremum of the agreement times shows equality throughout $[0,L]$. Since $L$ is arbitrary, this proves uniqueness on the common interval of existence. For negative curvature Theorem~\ref{thm:gauge} gives $\ker B_b^*=0$, so $G$ may be trivial.
\end{proof}

\begin{corollary}
Every closed hyperbolic three-manifold is dynamically stable for the harmonic traceless Ricci flow under all sufficiently small smooth perturbations of fixed volume. The limiting metric is harmonic critical for the Einstein--Hilbert functional. The analogous assertion holds on the standard three-sphere in the class invariant under independent coordinate sign changes in $\mathbb R^4$, and on a rectangular flat three-torus in the class invariant under coordinate reflections.
\end{corollary}
\begin{proof}
The hyperbolic assertion follows immediately from Theorem~\ref{thm:stability} and Corollary~\ref{cor:six}. A spherical Killing field is represented by a skew-symmetric $4\times4$ matrix. Commutation with every diagonal sign matrix forces it to vanish; likewise no first scalar harmonic is invariant. On the flat torus the Killing fields are parallel, and none is invariant under every reflection. The invariant parallel symmetric tensors are diagonal in the rectangular coordinates, giving a two-dimensional family of limits at fixed volume. Apply Theorem~\ref{thm:stability}.
\end{proof}

\subsection{The moving DeTurck gauge on the round sphere}
Let $b$ be a round metric on $S^3$ with sectional curvature $\kappa>0$ and volume $V_0$. The local conformal orbit $\mathscr M=\{\psi^*b:\psi\in\operatorname{Conf}_0(S^3)\}$ near $b$ is a smooth four-dimensional manifold, with tangent space $\mathcal K=\{ub:-\Delta_bu=3\kappa u\}$. Indeed the first harmonics have Hessian $-\kappa ub$, and the conformal Killing algebra has dimension ten, of which six dimensions generate isometries. These metrics all have volume $V_0$ and are stationary for the geometric flow, but need not be stationary for the fixed-background DeTurck equation.

For $g$ of volume $V_0$ near $b$, choose $\beta_0(g)\in\mathscr M$ by
\begin{equation}\label{eq:orbit-orth}
 g-\beta_0(g)\perp_{L^2(\beta_0(g))}T_{\beta_0(g)}\mathscr M.
\end{equation}
In local orbit coordinates the derivative of these equations in the orbit parameters at $b$ is the negative Gram matrix of a tangent basis. The implicit function theorem supplies a unique smooth local choice. Extend to all nearby metrics by setting $c(g)=(\Vol_g/V_0)^{2/3}$ and $\beta(g)=c(g)\beta_0(c(g)^{-1}g)$. Then $\beta(b)=b$ and $D\beta_b$ is the $L^2(b)$ orthogonal projection onto $\mathbb Rb\oplus\mathcal K$. The construction is equivariant under isometries of $b$. Define the regularized moving-gauge equation
\begin{equation}\label{eq:moving}
 \partial_t g=-2\widetilde{\mathcal R}_b(g)+\mathcal L_{W(g,\beta(g))}g.
\end{equation}
The fixed elliptic regularization is the one in Section~\ref{sec:analysis}; the moving background depends smoothly on $g$ into every Sobolev scale. Each nearby metric $c\psi^*b$ is an equilibrium, since $\Ric_g^0=0$, $ds_g=0$ and $\beta(g)=g$.
\begin{proposition}\label{prop:moving-linear}
The linearization of~\eqref{eq:moving} at $b$ is $\mathscr A_b^{\rm mov}=\mathscr A_b-\kappa\Pi_{\mathcal K}$, where $\Pi_{\mathcal K}$ is the fixed $L^2(b)$ projection. Its principal symbol is unchanged, its kernel is $\mathbb Rb\oplus\mathcal K$, zero is semisimple, and the remaining spectrum lies strictly in the left half-plane and is bounded away from zero.
\end{proposition}
\begin{proof}
Differentiating $W(g,g)=0$ shows that its two partial derivatives at $(b,b)$ are opposite, the first being $-(B_bh)^\sharp$. Thus the moving background adds $\mathcal L_{(B_bD\beta_bh)^\sharp}b$ to~\eqref{eq:lin}. The scale direction is annihilated; for $k=ub\in\mathcal K$ one has $B_bk=du/2$ and $\mathcal L_{(B_bk)^\sharp}b=\Hess_bu=-\kappa k$. The added term is smoothing and finite rank. The spectral decomposition of Theorem~\ref{thm:spectrum} leaves $\mathcal K$ and its orthogonal complement invariant, since other scalar eigenfunctions are orthogonal to first harmonics and TT and coclosed Lie-derivative tensors are orthogonal to pure traces. Therefore the four exceptional positive eigenvalues become zero, the constant scale direction remains a separate zero block, and all other blocks have strictly stable spectrum. This proves semisimplicity and the spectral gap.
\end{proof}
\begin{theorem}[Unrestricted stability of the regularized moving-gauge equation]\label{thm:moving}
For every integer $m\geq6$, all sufficiently small smooth $H^m$ perturbations of $b$ give unique global smooth solutions of~\eqref{eq:moving} converging exponentially in every $C^r$ norm to a metric $c\psi^*b$. If the initial volume is $V_0$, then $c=1$.
\end{theorem}
\begin{proof}
The moving-gauge map is smooth from $H^m$ to $H^{m-2}$; normal ellipticity is unchanged by the finite-rank correction of Proposition~\ref{prop:moving-linear}. The local theory of Section~\ref{sec:analysis} therefore applies. The five-dimensional equilibrium family $c\psi^*b$ is tangent to the kernel and exhausts nearby equilibria by the implicit function theorem applied to the range equation on the spectral complement. The normal-stability theorem~\cite{PSZ} gives global existence and exponential convergence in $H^m$, and Lemma~\ref{lem:smoothing} gives higher-norm convergence and smoothness. Since $\tr_g\widetilde{\mathcal R}_b(g)=-\delta_g\widetilde\theta_g/2$ has integral zero, the regularized equation preserves volume, including the Lie derivative term. The volume of $c\psi^*b$ is $c^{3/2}V_0$, which fixes $c$.
\end{proof}
Theorem~\ref{thm:moving} concerns the regularized equation. Undoing the DeTurck gauge alone does not remove the fixed finite-dimensional elliptic regularization. On invariant classes satisfying the hypotheses of Theorem~\ref{thm:local} the regularized projected tensor agrees with the original one; otherwise this identification is not asserted.

\subsection{Quadratic drift of the conformal background}
\begin{proposition}\label{prop:drift}
Let $g(t)$ be any smooth solution of the original flow~\eqref{eq:HT}, of volume $V_0$, remaining sufficiently close to $b$. Set $b(t)=\beta_0(g(t))$ and $v(t)=g(t)-b(t)$. For every integer $r\geq0$,
\[
 \|\partial_t b(t)\|_{C^r}\leq C_r\|v(t)\|_{C^1}\|v(t)\|_{H^2}.
\]
The estimate is independent of the dimension of the Killing kernel at $g(t)$.
\end{proposition}
\begin{proof}
At a fixed time write $b'=b(t)$. A tangent tensor $ub'$ of the orbit satisfies $B_{b'}^*du=\kappa ub'/2$ by the Hessian identity. Since $B_g \mathcal P_g(\Ric_g^0)=0$, $\langle \mathcal P_g(\Ric_g^0),B_g^*du\rangle_{L^2(g)}=0$. The difference of the adjoints and of the two Hilbert products is bounded by $C\|g-b'\|_{C^1}$ on a normalized tangent basis, uniformly in a small compact coordinate neighborhood of the orbit. Also $\|\mathcal P_g(\Ric_g^0)\|_{L^2(g)}\leq\|\Ric_g^0\|_{L^2(g)}\leq C\|g-b'\|_{H^2}$. Consequently $|\langle \mathcal P_g(\Ric_g^0),ub'\rangle_{L^2(b')}|\leq C\|v\|_{C^1}\|v\|_{H^2}$. Differentiating~\eqref{eq:orbit-orth} produces a linear system for the orbit-coordinate velocities with matrix equal to the Gram matrix plus an $O(\|v\|_{L^2})$ perturbation. Its inverse is uniformly bounded. Substitution of $\partial_t g=-2\mathcal P_g(\Ric_g^0)$ gives the bound on coordinate velocities; every $C^r$ norm of the tangent tensors is uniformly controlled on this finite-dimensional neighborhood.
\end{proof}
The rank-independent estimate and the drift bound separate the varying Killing kernel from the exceptional conformal gauge modes. The full nonlinear stability theorem for the original flow at unrestricted spherical perturbations would require an additional strong-norm regularity estimate or a method using only the available low-norm remainder.

\section{Integral Curvature Pinching and Global Berger Dynamics}\label{sec:berger}

\subsection{Variational existence criteria and integral pinching}
\begin{theorem}[Integral criterion for spherical equilibria]\label{thm:pinch}
Let $(M^3,g_0)$ be closed with constant positive scalar curvature. Suppose
\begin{equation}\label{eq:pinch}
 \mathcal N(g_0)^2\leq\frac{s_{g_0}^2}{24}\Vol_{g_0}.
\end{equation}
Equivalently, the squared $L^2(g_0)$ norm of the initial harmonic traceless Ricci velocity is at most $s_{g_0}^2\Vol_{g_0}/6$. Then $M$ carries a harmonic critical metric of positive constant sectional curvature, stationary for both volume-preserving flows, with volume $\Vol_{g_0}$. If $M$ is simply connected, it is diffeomorphic to $S^3$.
\end{theorem}
\begin{proof}
By~\eqref{eq:defect_csc}, the assumed inequality is equivalent to
\[\int_M|\Ric_{g_0}|^2\,dv_{g_0}\leq\frac38\int_M s_{g_0}^2\,dv_{g_0}.\] The theorem of Catino and Djadli~\cite[Theorem 1.3]{CD} gives a conformal metric of positive Ricci curvature; Hamilton's theorem~\cite{Hamilton1982} gives a spherical metric. Scale to the prescribed volume and use Corollary~\ref{cor:six}. The assertion on topology follows from the simply connected space-form theorem.
\end{proof}
\begin{corollary}
If a conformal class on $M^3$ has positive Yamabe constant $Y$ and a unit-volume Yamabe representative $g_Y$ with $\mathcal N(g_Y)^2\leq Y^2/24$, then the conclusions of Theorem~\ref{thm:pinch} hold.
\end{corollary}
\begin{proof}
The unit-volume Yamabe metric satisfies $s_{g_Y}=Y>0$; apply Theorem~\ref{thm:pinch} with $g_0=g_Y$.
\end{proof}
This is an existence criterion for an equilibrium, with the conformal deformation and Hamilton flow entering its proof. It is not a global convergence assertion for~\eqref{eq:HT} from the pinched initial metric.

The pinching inequality is scale invariant as a comparison: under $g\mapsto c^2g$ both sides scale by $c^{-1}$ in dimension three. More generally, if $s_g>0$ (not necessarily constant), the Catino--Djadli criterion is
\[
 \int_M|\Ric_g^0|^2\,dv_g\leq \tfrac1{24}\int_Ms_g^2\,dv_g.
\]
Writing $\operatorname{Sch}_g=\Ric_g-s_gg/4$ for the Schouten tensor, direct expansion of the second elementary symmetric polynomial of $g^{-1}\operatorname{Sch}_g$ gives $\sigma_2(\operatorname{Sch}_g)=s_g^2/48-|\Ric_g^0|^2/2$. Thus the above pinching is equivalent to $\int_M\sigma_2(\operatorname{Sch}_g)\,dv_g\geq0$. The constant-scalar-curvature hypothesis in Theorem~\ref{thm:pinch} is what expresses it exactly in terms of the initial velocity and the variational defect.

\begin{remark}[Toric collars]
For comparison with the integral pinching condition, consider a collar with flat torus sections, metric
\[
 g=ds^2+a(s)^2(d\theta+c(s)d\phi)^2+b(s)^2d\phi^2,
\]
and $m=-(\log(ab))'$. On an interval of decreasing section area, $m>0$. The slice shape operator has trace $-m$ and squared norm $(a'/a)^2+(b'/b)^2+a^2(c')^2/(2b^2)$, as follows by differentiating the induced two-metric and raising an index. The Gauss identity for unit normal geodesic slices gives
\[
 s_g=2m'-m^2-(a'/a)^2-(b'/b)^2-\frac{a^2(c')^2}{2b^2}.
\]
Consequently
\[
 (\log(am))'=\frac{(b'/b)^2}{m}+\frac{a^2(c')^2}{4b^2m}+\frac{s_g}{2m}.
\]
Thus $am$ is strictly increasing if $s_g>0$. If the collar, with meridional angle of period $2\pi$, is smoothly joined in the direction of decreasing area to a product of a spherical cap and a circle, at polar angle $0<\theta_0<\pi/2$, the product metric has $a=R\sin\theta_0$, $m=\cot\theta_0/R$ at the joint. Hence $am=\cos\theta_0<1$ there and $am<1$ is necessary at the entrance. The identity concerns this specified collar ansatz and orientation.
\end{remark}

\subsection{Global homogeneous trajectories and curvature energy}
On every locally homogeneous metric the scalar curvature is spatially constant. Hence Theorem~\ref{thm:stationary} shows that the projected equation coincides with the normalized Ricci equation along every locally homogeneous trajectory. We use this to give a global realization of convergence to a harmonic critical metric, without a smallness assumption or an assumption on the initial curvature sign.

Let $\omega_1,\omega_2,\omega_3$ be a left-invariant coframe on $SU(2)$, normalized by $[e_i,e_j]=2e_k$ for cyclic $(i,j,k)$. The Berger metrics are
\[
 g_{a,b}=a(\omega_1^2+\omega_2^2)+b\omega_3^2,\qquad a,b>0,\qquad x=b/a.
\]
The Ricci eigenvalues are $r_1=r_2=(4-2x)/a$, $r_3=2x/a$ and $s=(8-2x)/a$, by the unimodular Lie group curvature formula~\cite{Milnor}. The traceless eigenvalues are $4(1-x)/(3a)$ twice and $-8(1-x)/(3a)$ once. The volume is $2\pi^2a\sqrt b$.
\begin{theorem}[Global convergence on Berger spheres]\label{thm:berger}
For every initial Berger metric $g_{a_0,b_0}$ the harmonic traceless Ricci flow has a unique trajectory within this family defined for all $t\geq0$. It converges smoothly and exponentially to the standard spherical metric of the same volume, with scale $a_*=(a_0^2b_0)^{1/3}$. If $x(0)\ne1$, then
\[
 \lim_{t\to\infty}e^{8t/a_*}(x(t)-1)=\ell\ne0.
\]
\end{theorem}
\begin{proof}
Since $\mathcal P_g(\Ric_g^0)=\Ric_g^0$, the two parameter equations are $\dot a=8(x-1)/3$ and $\dot b=16x(1-x)/3$. Volume preservation gives $a=a_*x^{-1/3}$ and $b=a_*x^{2/3}$, reducing the evolution to
\begin{equation}\label{eq:berger}
 \dot x=\frac8{a_*}x^{4/3}(1-x).
\end{equation}
Its vector field points toward $1$ on both components of $(0,\infty)\setminus\{1\}$. The solution stays in the compact interval between $x(0)$ and $1$, so it exists globally and converges to $1$. Setting $y=x-1$ gives $\dot y=-(8/a_*)x^{4/3}y$, hence exponential convergence. Integrating once more,
\[
 e^{8t/a_*}y(t)=y(0)\exp\left(-\frac8{a_*}\int_0^t(x(\tau)^{4/3}-1)\,d\tau\right).
\]
The integral converges and the limit is nonzero for $y(0)\ne0$. The metric coefficients and all spatial derivatives converge exponentially. Uniqueness within the Berger family follows from the scalar ODE~\eqref{eq:berger}; cf. the classical homogeneous Ricci-flow analysis~\cite{IsenbergJackson}.
\end{proof}
\begin{corollary}
For a Berger metric with positive scalar curvature, the pinching criterion~\eqref{eq:pinch} is equivalent to $4/7\leq x\leq4/3$. This interval is invariant under~\eqref{eq:berger}. Nevertheless the entire positive half-line is a basin of convergence within the Berger family. The functional $E(g)=\int_M|\Ric_g^0|^2\,dv_g$ need not decrease, even on trajectories with positive Ricci curvature.
\end{corollary}
\begin{proof}
The pointwise ratio is $|\Ric_g^0|^2/s_g^2=(8/3)((1-x)/(4-x))^2$. For $0<x<4$, the pinching inequality is $8|1-x|\leq4-x$, which gives the stated interval. It is invariant by monotone motion toward $1$. With $V_0$ denoting the conserved volume,
\begin{align*}
 E(g(t))&=\frac{32V_0}{3a_*^2}x^{2/3}(1-x)^2,\\
 \frac{d}{dt}E(g(t))&=\frac{512V_0}{9a_*^3}x(1-x)^2(1-4x).
\end{align*}
For $0<x(0)<1/4$, Ricci curvature remains positive and $E$ increases strictly until $x=1/4$, then decreases to zero. Since volume is constant and $F(g)=0$, the functionals $\Vol_g^{1/3}E(g)$ and $E+F/2$ also fail to be nonincreasing. On these trajectories, however,
\[
 \mathcal S_g=\frac{V_0}{a_*}(8-2x)x^{1/3},\qquad
 \frac{d}{dt}\mathcal S_g=\frac{64V_0}{3a_*^2}x^{2/3}(1-x)^2=2E(g).
\]
This last identity also follows from~\eqref{eq:total_scalar}.
\end{proof}

\subsection{Relation to fourth-order conformal evolution}
For a conformal metric $g_u=e^{2u}g$ in dimension three, the traceless Ricci tensor is $\Ric_{g_u}^0=\Ric_g^0-(\Hess_gu-du\otimes du)^0$. The scaling of norms and volume therefore gives
\[
 E(g_u)=\int_Me^{-u}|\Ric_g^0-(\Hess_gu-du\otimes du)^0|_g^2\,dv_g.
\]
At an Einstein metric, differentiation twice at $u=t\phi$ gives $\left.\tfrac{d^2}{dt^2}E(e^{2t\phi}g)\right|_{t=0}=2\int_M|(\Hess_g\phi)^0|^2\,dv_g$. The same Hessian holds for the fixed-volume conformal path of initial tangent $2\phi g$ when $\phi$ has mean zero, since the first variation vanishes. The resulting scalar Euler--Lagrange operator has fourth-order principal part, unlike the projected flow, whose scalar DeTurck principal mode is $-|\xi|^2/9$.

Chang~\cite{Chang} studies a volume-normalized conformal evolution of $\Vol_g^{1/3}E(g)$. In our sign convention, writing $\rho=|\Ric_g^0|^2$ and $\bar\rho=E(g)/\Vol_g$, its equation is $\partial_tg=2(\Delta_gs_g+3\rho-3\bar\rho)g$. For a conformal velocity $vg$ with $\int_Mv\,dv_g=0$, the conformal variation computed in Proposition~\ref{prop:energy} gives
\[
 DE_g(vg)=-\tfrac16\int_Mv(\Delta_gs_g+3\rho-3\bar\rho)\,dv_g.
\]
Consequently along Chang's equation the volume is constant and $dE/dt=-\tfrac13\int_M(\Delta_gs_g+3\rho-3\bar\rho)^2\,dv_g\leq0$. This contrasts with the Berger dynamics above. Under the small-energy and Einstein-background hypotheses of Chang's convergence theorem, its limiting metric is also a harmonic critical metric and an equilibrium of~\eqref{eq:HT}. At a constant-scalar-curvature initial metric,~\eqref{eq:defect_csc} identifies the initial energy with the squared variational defect and one quarter of the squared projected velocity. The comparison concerns the variational data and equilibrium geometry, without identifying the two flows.

\subsection{Sharp integral pinching in harmonic variational variables}
The integral condition in Theorem~\ref{thm:pinch} has a conformal-geometric origin. A different, sharp topological pinching theorem was recently established by Wang and Wei~\cite[Theorem 1.1]{WangWei2026}: if a connected closed three-manifold with $\bar s_g>0$ is not diffeomorphic to a spherical space form, then $E(g)\geq\bar s_g^2\Vol_g/6$, with equality exactly for metrics locally isometric to $S^2(a)\times\mathbb R$. We translate this result into the harmonic variational and dynamical quantities of Section~\ref{sec:projected}.

\begin{theorem}[Sharp criterion for spherical harmonic equilibria]\label{thm:sharp_harmonic_pinching}
Let $(M^3,g)$ be connected and closed with $\bar s_g>0$. Each of the following three inequalities is equivalent to the others:
\begin{align}
 9\|\mathcal P_g(\Ric_g^0)\|_{L^2}^2-4\mathcal N(g)^2+\tfrac13 F(g)
 &<\tfrac56\bar s_g^2\Vol_g,\label{eq:sharp_defect}\\
 D\mathcal S_g(-2\mathcal P_g(\Ric_g^0))+3\|B_g^*\theta_g\|_{L^2}^2
 &<\tfrac13\bar s_g^2\Vol_g,\label{eq:sharp_velocity}\\
 \|\Ric_g^{\mathrm{TT}}\|_{L^2}^2+\|S_g\alpha_g\|_{L^2}^2
 &<\tfrac16\bar s_g^2\Vol_g.\label{eq:sharp_ahlfors}
\end{align}
If any of these holds, $M$ admits a metric of constant positive sectional curvature, of volume $\Vol_g$, which is a harmonic critical metric and an equilibrium of both volume-preserving flows. At the corresponding non-strict thresholds, either $M$ is diffeomorphic to a spherical space form or $g$ is locally isometric to $S^2(a)\times\mathbb R$ for some $a>0$.

For $s_g=\mathrm{const}>0$ the equivalent strict criteria become
\begin{equation}\label{eq:sharp_csc}
 \mathcal N(g)^2<\frac{s_g^2}{6}\Vol_g,
 \qquad \|-2\mathcal P_g(\Ric_g^0)\|_{L^2}^2<\frac23s_g^2\Vol_g,
\end{equation}
and the constants $1/6$ and $2/3$ cannot be increased in these respective strict inequalities.
\end{theorem}
\begin{proof}
In dimension three,~\eqref{eq:defectn} reads
\[
 5E(g)=9\|\mathcal P_g(\Ric_g^0)\|_{L^2}^2-4\mathcal N(g)^2+\tfrac13F(g).
\]
The first-variation calculation of Proposition~\ref{prop:total_scalar}, valid as a directional derivative whether or not a trajectory has been constructed, yields
\[
 2E(g)=D\mathcal S_g(-2\mathcal P_g(\Ric_g^0))+3\|B_g^*\theta_g\|_{L^2}^2.
\]
Together with~\eqref{eq:ahlfors_E}, these identities show that all three strict inequalities are exactly $E(g)<\bar s_g^2\Vol_g/6$. The theorem of Wang and Wei gives the spherical topology, with the stated alternative at equality. A spherical space form carries a constant positive sectional curvature metric, which can be scaled to the required volume; apply Corollary~\ref{cor:six}. Equation~\eqref{eq:defect_csc} gives~\eqref{eq:sharp_csc}. For the product metric on $S^2(a)\times S^1$, with the sphere of radius $a$, the Ricci eigenvalues are $a^{-2},a^{-2},0$. Thus $s_g=2a^{-2}$ and $|\Ric_g^0|^2=s_g^2/6$. Its fundamental group is infinite, so it admits no metric of constant positive sectional curvature. This proves sharpness of the two constants.
\end{proof}
The strict threshold in~\eqref{eq:sharp_csc} is four times the threshold in~\eqref{eq:pinch}. The latter additionally provides a metric of positive Ricci curvature in the given conformal class by the theorem of Catino and Djadli. The sharp topological criterion uses Wang and Wei's theorem and does not assert that the original projected evolution reaches the spherical equilibrium.

\subsection{Initial dissipation of relative Ricci pinching}
Although the unweighted energy $E$ need not decrease, a different curvature functional exhibits a definite first-variation sign at metrics of constant positive scalar curvature. On the open set of metrics with $s_g>0$ in any dimension $n\geq3$, define
\begin{equation}\label{eq:relative_pinching}
 \mathcal Q(g)=\frac1{\Vol_g}\int_M\frac{|\Ric_g^0|_g^2}{s_g^2}\,dv_g.
\end{equation}
It is invariant under constant rescaling and diffeomorphisms. At a constant-scalar-curvature metric it equals $E(g)/(s_g^2\Vol_g)$.

\begin{theorem}[Initial relative curvature dissipation]\label{thm:relative_dissipation}
Let $(M^3,g)$ be connected and closed with constant scalar curvature $s_g>0$. Then
\begin{align}
 D\mathcal Q_g(-2\mathcal P_g(\Ric_g^0))
 &\leq -\frac{2}{s_g^2\Vol_g}\int_M|\nabla\Ric_g^0|^2\,dv_g\notag\\
 &\quad-\frac{4}{s_g^3\Vol_g}\int_M|\Ric_g^0|^2
 \left(|\Ric_g^0|-\frac{s_g}{\sqrt6}\right)^2\,dv_g.\label{eq:relative_dissipation}
\end{align}
The directional derivative is zero if and only if $g$ is a metric of constant positive sectional curvature or is locally isometric to $S^2(a)\times\mathbb R$, $a>0$. In particular, it is strictly negative at every non-Einstein constant-scalar-curvature metric of positive Ricci curvature. These assertions also give the initial derivative along every smooth solution of~\eqref{eq:HT} with such initial metric.
\end{theorem}
\begin{proof}
At the initial metric, $\mathcal P_g(\Ric_g^0)=\Ric_g^0$, $B_g^*\theta_g=0$, and $w=0$. The initial volume density variation vanishes and~\eqref{eq:scalar-evol} gives $Ds_g(-2\Ric_g^0)=2|\Ric_g^0|^2$. Both this identity and the energy variation in Proposition~\ref{prop:energy} depend only on the tangent vector and so apply independently of existence of the nonlinear trajectory. Differentiating~\eqref{eq:relative_pinching} yields
\begin{align}
 D\mathcal Q_g(-2\Ric_g^0)
 &=\frac{DE_g(-2\Ric_g^0)}{s_g^2\Vol_g}
 -\frac{4}{s_g^3\Vol_g}\int_M|\Ric_g^0|^4\,dv_g.\label{eq:relative_firstvar}
\end{align}
Write $T=g^{-1}\Ric_g^0$. In an orthonormal eigenframe of $T$, with eigenvalues $\lambda_i$ and $\sum_i\lambda_i=0$, the three-dimensional curvature decomposition gives $R_{ikik}=\lambda_i+\lambda_k+s_g/6$ for $i\ne k$. Consequently
\[
 \langle\mathring R_g\Ric_g^0,\Ric_g^0\rangle_g
 =-2\operatorname{tr}(T^3)-\tfrac{s_g}{6}|\Ric_g^0|^2.
\]
The energy identity~\eqref{eq:energy-evol} at $w=0$, $ds_g=0$ now gives the exact formula
\begin{align}
 s_g^3\Vol_g\,D\mathcal Q_g(-2\Ric_g^0)
 &=-2s_g\int_M|\nabla\Ric_g^0|^2\,dv_g\notag\\
 &\quad-\int_M\left(8s_g\operatorname{tr}(T^3)
 +\tfrac23s_g^2|\Ric_g^0|^2+4|\Ric_g^0|^4\right)dv_g.\label{eq:relative_exact}
\end{align}
For a real symmetric trace-free endomorphism in dimension three,
 $|\operatorname{tr}(T^3)|\leq |T|^3/\sqrt6$.
Indeed, maximizing or minimizing the sum of cubes under fixed sum zero and fixed positive squared norm gives at most two distinct eigenvalues by Lagrange multipliers; the extremal triples are permutations of $(2b,-b,-b)$ and $(-2b,b,b)$, $b>0$. Substitution and completion of the square in~\eqref{eq:relative_exact} give~\eqref{eq:relative_dissipation}.

If the derivative is zero, $\Ric_g^0$ is parallel and its norm is constant by connectedness. Either it vanishes, in which case $g$ is Einstein and hence has constant positive sectional curvature, or $|\Ric_g^0|=s_g/\sqrt6$ and $\operatorname{tr}(T^3)=-|T|^3/\sqrt6$. The extremal eigenvalue triple is then $(-s_g/3,s_g/6,s_g/6)$, so the Ricci endomorphism has eigenvalues $(0,s_g/2,s_g/2)$. It is parallel, and its orthogonal parallel eigendistributions give a local Riemannian product of a line and a surface of constant Gaussian curvature $s_g/2>0$. By the de Rham splitting theorem on the complete simply connected Riemannian cover, the universal cover is isometric to $S^2(\sqrt{2/s_g})\times\mathbb R$. In the Einstein case the universal cover is a sphere of radius $\sqrt{6/s_g}$. Conversely, for a metric of either stated type, direct substitution in~\eqref{eq:relative_exact} gives zero. The non-Einstein equality case has a zero Ricci eigenvalue, proving the strict statement for positive Ricci curvature.
\end{proof}

\begin{corollary}[Geometric improvement of positive Ricci metrics]\label{cor:finite_relative}
Let $(M^3,g)$ be connected and closed, with constant scalar curvature and positive Ricci curvature, and suppose that $g$ is not Einstein. Set
\[
 \mathcal M(g)=\max_{x\in M}\frac{|\Ric_g^0(x)|_g^2}{s_g(x)^2}.
\]
There exists a smooth family of metrics $G(t)$, harmonic relative to $g$, with $G(0)=g$, $G'(0)=-2\mathcal P_g(\Ric_g^0)$ and $\Vol_{G(t)}=\Vol_g$, such that for every sufficiently small $t>0$
\begin{equation}\label{eq:finite_relative}
 \Ric_{G(t)}>0,\qquad \mathcal S_{G(t)}>\mathcal S_g,\qquad
 \mathcal Q(G(t))<\mathcal Q(g),\qquad \mathcal M(G(t))<\mathcal M(g).
\end{equation}
The same inequalities hold along any smooth projected flow with initial metric $g$, for sufficiently small positive time.
\end{corollary}
\begin{proof}
At the initial metric the projected direction equals $h=-2\Ric_g^0$. Put $p=|\Ric_g^0|^2/s_g^2$ and $T=g^{-1}\Ric_g^0$. The pointwise Ricci-flow evolution of the squared norm of the traceless Ricci tensor, together with the spatially constant conformal variation $(2s_g/3)g$, gives
\[
 D(|\Ric^0|^2)_g(h)=\Delta_g|\Ric_g^0|^2-2|\nabla\Ric_g^0|^2+4\langle\mathring R_g\Ric_g^0,\Ric_g^0\rangle_g.
\]
Indeed, the Ricci-flow formula has the additional term $(4s_g/3)|\Ric_g^0|^2$, which is cancelled by the constant conformal variation. Since $Ds_g(h)=2|\Ric_g^0|^2$ and $s_g$ is constant, the same curvature algebra as in Theorem~\ref{thm:relative_dissipation} yields
\begin{align*}
 Dp_g(h)&=\Delta_g p-\frac{2}{s_g^2}|\nabla\Ric_g^0|^2
 -\frac{8}{s_g^2}\tr(T^3)-\frac23s_gp-4s_gp^2\\
 &\leq \Delta_g p-\frac{2}{s_g^2}|\nabla\Ric_g^0|^2
 -4s_gp\left(\sqrt p-\frac1{\sqrt6}\right)^2.
\end{align*}
At every point of maximum of $p$, its value is positive and $\Delta_g p\leq0$. The derivative is strictly negative unless all inequalities are equalities, requiring $p=1/6$ and $\tr(T^3)=-|T|^3/\sqrt6$. As in Theorem~\ref{thm:relative_dissipation}, the latter conditions give a zero Ricci eigenvalue, contrary to positive Ricci curvature. Thus $Dp_g(h)<0$ at every maximizer. For any smooth metric curve with initial velocity $h$, the upper right derivative of the maximum of $p$ is bounded above by the maximum of $Dp_g(h)$ over the compact initial maximizing set (by taking subsequences of maximizing points as $t\downarrow0$). This upper bound is strictly negative. Consequently the last strict inequality in~\eqref{eq:finite_relative} holds for sufficiently small positive $t$.

To realize all the inequalities without a flow existence hypothesis, let $g_t=g+th$ and set
\[
 G(t)=\left(\frac{\Vol_g}{\Vol_{g_t}}\right)^{2/3}g_t.
\]
For sufficiently small $|t|$ these metrics are positive definite. The Chen--Nagano condition $B_g(h)=0$ and linearity imply $B_g(G(t))=0$ (cf.~\cite[Lemma 2.3]{ChenNagano1984}). The first variation of $\Vol_{g_t}$ vanishes because $h$ is trace-free, so $G'(0)=h$ and the volume is preserved exactly. Positive Ricci curvature is open in the $C^2$ topology; Proposition~\ref{prop:total_scalar} gives $D\mathcal S_g(h)=2E(g)>0$, and Theorem~\ref{thm:relative_dissipation} gives $D\mathcal Q_g(h)<0$. Together with the maximum estimate, these prove~\eqref{eq:finite_relative} for $G(t)$ and for any smooth projected trajectory starting at $g$.
\end{proof}
The corollary improves both the average and the maximum of the relative Ricci anisotropy while preserving positive Ricci curvature and total volume. Its finite harmonic deformation need not have constant scalar curvature at later parameters; the improvement requires only the initial constant-scalar-curvature condition.

\begin{remark}[Relative pinching and scalar curvature variance]
For $\bar s_g>0$ put $\mathcal Q_{\mathrm{av}}(g)=E(g)/(\bar s_g^2\Vol_g)$. At constant positive scalar curvature, $\mathcal Q_{\mathrm{av}}(g)=\mathcal Q(g)$, but their derivatives need not agree. For $h=-2\mathcal P_g(\Ric_g^0)$ at such a metric, differentiation gives the exact relation
\[
 D\mathcal Q_{\mathrm{av},g}(h)-D\mathcal Q_g(h)
 =\frac{4}{s_g^3\Vol_g}\int_M\left(|\Ric_g^0|^2-\frac{E(g)}{\Vol_g}\right)^2dv_g.
\]
Indeed $D\bar s_g(h)=2E(g)/\Vol_g$, while the pointwise scalar curvature derivative is $2|\Ric_g^0|^2$. For any smooth projected trajectory starting at this metric, differentiation of $F(g(t))$ twice gives
\[
 \left.\frac{d^2 F(g(t))}{dt^2}\right|_{t=0}
 =8\int_M\left(|\Ric_g^0|^2-\frac{E(g)}{\Vol_g}\right)^2dv_g.
\]
The variance term thus measures precisely the difference between the two initial relative curvature variations. In particular, the dissipation theorem is an initial-variation result; it does not presume preservation of constant scalar curvature by the projected flow.
\end{remark}

\section{Harmonic Deformations and Geometric Rigidity}\label{sec:geometric_rigidity}

The initial curvature identities of Section~\ref{sec:projected} and the three-dimensional pinching results of Section~6 have geometric consequences in arbitrary dimension. We first establish a deformation theorem for scalar-flat metrics, then examine the equality geometry of relative Ricci dissipation and its relation to the upper intermediate Ricci bound of Li, Matinpour and Petersen. Finally, we relate the same harmonic direction to the area of stable minimal hypersurfaces.

Throughout this section, $(M^n,g)$ is connected and closed, $n\geq3$. When $s_g$ is constant, set
\begin{equation}\label{eq:rigidity_harmonic_curve}
 h=-2\Ric_g^0=-2\mathcal P_g(\Ric_g^0),\qquad
 g_t=g+th,\qquad G(t)=\left(\frac{\Vol_g}{\Vol_{g_t}}\right)^{2/n}g_t.
\end{equation}
The contracted Bianchi identity gives $B_g(h)=0$ and $\tr_g h=0$. Compactness and the linearity of $B_g$ imply that $G(t)$ is a smooth family of positive definite metrics harmonic relative to $g$ for sufficiently small $|t|$ (Chen--Nagano~\cite[Lemma~2.3]{ChenNagano1984}). Its volume is exactly $\Vol_g$ and $G'(0)=h$. The first variation of scalar curvature, using $\delta_g h=0$, is
\begin{equation}\label{eq:rigidity_scalar_first}
 Ds_g(h)=-\Delta_g\tr_g h+\delta_g\delta_g h-\langle\Ric_g,h\rangle_g
 =2|\Ric_g^0|^2.
\end{equation}
In particular $D\mathcal S_g(h)=2E(g)$, where $E(g)=\int_M|\Ric_g^0|^2\,dv_g$. The finite family~\eqref{eq:rigidity_harmonic_curve} realizes these initial variations independently of the existence of a smooth projected trajectory. All derivatives in this section are taken at the initial metric.

\subsection{Scalar-flat metrics and positive scalar curvature}

The classical scalar-flat rigidity principle of Bourguignon (see~\cite[\S4.49]{Besse1987}) states that a scalar-flat metric which is not Ricci-flat can be deformed to a metric of positive scalar curvature. This principle also occurs in the work of Schoen and Yau on the topology of manifolds of positive scalar curvature~\cite{SchoenYau1979}. The harmonic variational framework provides a distinguished finite geometric realization of this deformation, followed by a conformal change.

\begin{theorem}[Harmonic deformation of scalar-flat metrics]\label{thm:scalarflat_harmonic}
Let $(M^n,g)$ be connected and closed, $n\geq3$, and suppose that $s_g=0$. Either $g$ is Ricci-flat, or the normalized harmonic family~\eqref{eq:rigidity_harmonic_curve}, with $h=-2\Ric_g$, has the following property: for every sufficiently small $t>0$, the conformal class of $G(t)$ contains a metric of constant positive scalar curvature. In particular, $M$ admits a metric of constant positive scalar curvature.
\end{theorem}
\begin{proof}
Assume $\Ric_g\not\equiv0$. Consider the conformal Laplacian
\[
 L_{G(t)}=-\frac{4(n-1)}{n-2}\Delta_{G(t)}+s_{G(t)}.
\]
At $t=0$ its lowest eigenvalue is zero and simple, with positive $L^2(g)$-normalized eigenfunction $\Vol_g^{-1/2}$, by connectedness. Smooth perturbation of this simple eigenvalue gives a differentiable branch $\lambda(t)$ of lowest eigenvalues, with a smooth branch of normalized eigenfunctions (one may first identify the varying $L^2$ spaces by the volume-density isometries; see~\cite{Kato}). Differentiate the eigenvalue equation at $t=0$ and pair with the constant eigenfunction. The terms involving the derivative of the eigenfunction cancel by self-adjointness, and the derivative of the Laplacian on a constant is zero. Using~\eqref{eq:rigidity_scalar_first}, we obtain
\begin{equation}\label{eq:scalarflat_eigenvalue}
 \lambda'(0)=\frac{1}{\Vol_g}\int_M Ds_g(h)\,dv_g
 =\frac{2}{\Vol_g}\int_M|\Ric_g|^2\,dv_g>0.
\end{equation}
Consequently $\lambda(t)>0$ for every sufficiently small $t>0$. If $u_t$ is its positive eigenfunction, the conformal scalar curvature formula gives
\[
 s_{u_t^{4/(n-2)}G(t)}=u_t^{-(n+2)/(n-2)}L_{G(t)}u_t
 =\lambda(t)u_t^{-4/(n-2)}>0.
\]
The solution of the Yamabe problem~\cite{Aubin,LeeParker1987} then supplies a metric of constant positive scalar curvature in this conformal class. This proves the assertion.
\end{proof}

\begin{corollary}[Rigidity under a scalar-curvature obstruction]\label{cor:scalar_obstruction}
If a connected closed $n$-manifold, $n\geq3$, admits no metric of positive scalar curvature, every metric of nonnegative scalar curvature on it is Ricci-flat. In dimension three every such metric is flat. In particular, for $3\leq n\leq7$, every metric of nonnegative scalar curvature on $T^n$ is flat.
\end{corollary}
\begin{proof}
If $s_g\geq0$ and $s_g\not\equiv0$, the Rayleigh quotient of the conformal Laplacian has strictly positive lowest eigenvalue: otherwise the minimizing eigenfunction would be constant and annihilated by $s_g$, an impossibility. Its positive first eigenfunction therefore produces a conformal metric of positive scalar curvature. Thus $s_g=0$, and Theorem~\ref{thm:scalarflat_harmonic} forces $\Ric_g=0$. In dimension three this gives $R_g=0$. For the torus in the stated dimensions the scalar-curvature obstruction is the theorem of Schoen and Yau~\cite{SchoenYau1979}. Since $b_1(T^n)=n$, the Bochner formula on the resulting Ricci-flat metric makes all harmonic one-forms parallel. A basis of these forms gives a parallel coframe, so the metric is flat.
\end{proof}

The conformal change in Theorem~\ref{thm:scalarflat_harmonic} is made after the harmonic deformation. In accordance with Remark~\ref{rem:conformal_B}, the final Yamabe representative is not asserted to remain harmonic relative to the original metric.

\subsection{Relative Ricci dissipation in higher dimensions}

For arbitrary $n\geq3$ and $s_g>0$, use the functional $\mathcal Q$ defined by~\eqref{eq:relative_pinching}. Let $W_g$ be the Weyl tensor, with the same curvature convention as the action $\mathring R_g$ in Section~\ref{sec:projected}. Write
\[
 \mathcal W(g)=\int_M W_{ikjl}(\Ric_g^0)^{ij}(\Ric_g^0)^{kl}\,dv_g.
\]
This is the Weyl contribution to the initial relative curvature variation.

\begin{theorem}[Geometric rigidity of initial relative dissipation]\label{thm:relative_all_n}
Suppose that $s_g$ is a positive constant and $\mathcal W(g)\leq0$. Then
\begin{align}
 D\mathcal Q_g(-2\mathcal P_g(\Ric_g^0))
 &\leq -\frac{2}{s_g^2\Vol_g}\int_M|\nabla\Ric_g^0|^2\,dv_g
 +\frac{4\mathcal W(g)}{s_g^2\Vol_g}\notag\\
 &\quad-\frac{4}{s_g^3\Vol_g}\int_M|\Ric_g^0|^2
 \left(|\Ric_g^0|-\frac{s_g}{\sqrt{n(n-1)}}\right)^2dv_g.
 \label{eq:relative_all_n}
\end{align}
The derivative is nonpositive, and it is zero if and only if either $g$ is Einstein or the universal Riemannian cover is a product $\mathbb R\times (N^{n-1},g_N)$, where $N$ is complete, simply connected and Einstein with $\Ric_{g_N}=(s_g/(n-1))g_N$.

If $W_g=0$, the equality cases are precisely the metrics whose universal Riemannian covers are $S^n(\kappa)$ or $\mathbb R\times S^{n-1}(c)$, where the sectional curvatures are $\kappa=s_g/(n(n-1))$ and $c=s_g/((n-1)(n-2))$, respectively.
\end{theorem}
\begin{proof}
At the initial metric $h=-2\Ric_g^0$ is also the volume-normalized Ricci velocity. The classical Ricci-flow evolution of $|\Ric^0|^2$ and the constant conformal part of the normalized velocity give (cf.~\cite{Hamilton1982,ChowLuNi2006})
\begin{equation}\label{eq:relative_general_norm}
 D(|\Ric^0|^2)_g(h)=\Delta_g|\Ric_g^0|^2-2|\nabla\Ric_g^0|^2
 +4\langle\mathring R_g\Ric_g^0,\Ric_g^0\rangle_g.
\end{equation}
Indeed the unnormalized Ricci-flow formula includes the term $4s_g|\Ric_g^0|^2/n$, which is cancelled by the constant conformal variation $(2s_g/n)g$. With $T=g^{-1}\Ric_g^0$, curvature decomposition gives
\begin{align*}
 \langle\mathring R_g\Ric_g^0,\Ric_g^0\rangle_g
 &=W_{ikjl}(\Ric_g^0)^{ij}(\Ric_g^0)^{kl}
 -\frac{2}{n-2}\tr(T^3)-\frac{s_g}{n(n-1)}|\Ric_g^0|^2.
\end{align*}
For example, the last two terms follow in an eigenframe of $T$, with eigenvalues $a_i$, by summing $a_i a_j((a_i+a_j)/(n-2)+s_g/(n(n-1)))$ over $i\ne j$ and using $\sum_i a_i=0$. Combining~\eqref{eq:relative_general_norm} with~\eqref{eq:rigidity_scalar_first}, for $p=|\Ric_g^0|^2/s_g^2$ one obtains
\begin{align}
 Dp_g(h)&=\Delta_g p-\frac{2}{s_g^2}|\nabla\Ric_g^0|^2
 +\frac{4}{s_g^2}W_{ikjl}(\Ric_g^0)^{ij}(\Ric_g^0)^{kl}\notag\\
 &\quad-\frac{8}{(n-2)s_g^2}\tr(T^3)
 -\frac{4s_g}{n(n-1)}p-4s_gp^2.\label{eq:relative_all_n_point}
\end{align}
For a symmetric trace-free endomorphism, Okumura's algebraic inequality is
\[
 \tr(T^3)\geq-\frac{n-2}{\sqrt{n(n-1)}}|T|^3.
\]
To see the equality characterization, minimize the sum of cubes under fixed nonzero squared norm and zero sum. Lagrange multipliers yield at most two eigenvalues, and comparison of their multiplicities gives the minimum at one negative eigenvalue and $n-1$ equal positive eigenvalues. The corresponding sharp value is the displayed bound. Substitution in~\eqref{eq:relative_all_n_point} completes the curvature terms to the square $-4s_gp(\sqrt p-1/\sqrt{n(n-1)})^2$. The first variation of the volume density vanishes, and integration gives~\eqref{eq:relative_all_n}.

If the derivative vanishes, all nonpositive terms in the integrated bound vanish. Hence $\Ric_g^0$ is parallel, its norm is constant, and $\mathcal W(g)=0$. Either $\Ric_g^0=0$ or $|\Ric_g^0|=s_g/\sqrt{n(n-1)}$. In the second case the algebraic inequality must be an equality, giving the Ricci eigenvalues $0,s_g/(n-1),\ldots,s_g/(n-1)$. The corresponding eigendistributions are parallel. The de Rham decomposition of the complete simply connected cover gives the claimed product, with the stated Einstein constant on $N$. Conversely, the Einstein case is stationary; in the product case the deformation with velocity $h$ rescales the two factors by spatially constant factors, and $|\Ric^0|^2/s^2=1/(n(n-1))$ throughout this product deformation. Thus the derivative of $\mathcal Q$ vanishes. If $W_g=0$, the curvature decomposition gives constant sectional curvature on the Einstein manifold, or on the Einstein factor, with the constants in the statement. In both cases the universal cover has the claimed isometry type.
\end{proof}

\begin{corollary}[Finite improvement of relative curvature]\label{cor:relative_all_n}
Suppose that the hypotheses of Theorem~\ref{thm:relative_all_n} hold and that $g$ is neither Einstein nor locally of the product type in that theorem. The volume-preserving harmonic family $G(t)$ in~\eqref{eq:rigidity_harmonic_curve} satisfies $s_{G(t)}>0$, $\mathcal S_{G(t)}>\mathcal S_g$ and $\mathcal Q(G(t))<\mathcal Q(g)$ for all sufficiently small $t>0$. If, in addition, $\Ric_g>0$ and the Weyl contraction in~\eqref{eq:relative_all_n_point} is nonpositive pointwise, then $\Ric_{G(t)}>0$ and
\[
 \max_M\frac{|\Ric_{G(t)}^0|^2}{s_{G(t)}^2}<\max_M\frac{|\Ric_g^0|^2}{s_g^2}
\]
for all sufficiently small $t>0$.
\end{corollary}
\begin{proof}
Theorem~\ref{thm:relative_all_n} gives strict negative initial variation of $\mathcal Q$, while $D\mathcal S_g(h)=2E(g)>0$. Positivity of scalar or Ricci curvature persists by openness. At an initial maximizer of $p>0$, the Laplacian is nonpositive, and the square estimate following~\eqref{eq:relative_all_n_point} gives $Dp_g(h)<0$ unless $p=1/(n(n-1))$ and the cubic inequality is an equality. As shown above, these equalities entail a zero Ricci eigenvalue, contrary to $\Ric_g>0$. Compactness of the maximizing set and the maximum-variation argument of Corollary~\ref{cor:finite_relative} give the strict inequality for the maximum.
\end{proof}

\begin{remark}[Conformal flatness and classical pinching]
In dimension three $W_g=0$ identically, irrespective of the Cotton tensor; hence Theorem~\ref{thm:relative_all_n} recovers Theorem~\ref{thm:relative_dissipation} without any conformal-flatness hypothesis. In dimensions $n\geq4$, $W_g=0$ is equivalent to local conformal flatness. The classical integral pinching theorem of Catino~\cite{Catino2016} for compact locally conformally flat metrics of constant positive scalar curvature has spherical, cylindrical and rotationally symmetric Derdzi\'nski equality geometries. Our criterion, in contrast, distinguishes spherical and cylindrical metrics by the vanishing of the initial relative curvature variation. In particular, the nonparallel Derdzi\'nski metrics have strictly negative initial variation. The result concerns the initial velocity and does not require the evolving metrics to remain conformally flat or to have constant scalar curvature.
\end{remark}

\subsection{Upper intermediate Ricci pinching and rational homology spheres}

For an algebraic curvature tensor $R$ at a point of $M$, define the upper second intermediate Ricci curvature by
\[
 \operatorname{Ric}^{2}(R)=\max_{v,e_1,e_2}\{K(v,e_1)+K(v,e_2)\},
\]
where the maximum is over orthonormal triples. Here the superscript $2$ designates the intermediate curvature, not the square of a Ricci tensor. The sharp upper bound of Li, Matinpour and Petersen~\cite[Theorem~1.1]{LiMatinpourPetersen2026} is
\begin{equation}\label{eq:petersen_bound}
 \frac12\operatorname{Ric}^{2}(R_g)\leq\frac{s_g}{(n-1)(n-2)},\qquad n\geq5.
\end{equation}
Under this bound all harmonic differential forms of intermediate degree are parallel. For a nonflat closed connected manifold their theorem gives a dichotomy: the universal cover is a compact rational homology sphere if the fundamental group is finite, and a standard cylinder otherwise. Strict inequality at one point implies the first alternative.

\begin{theorem}[Harmonic variational criteria for rational homology spheres]\label{thm:petersen_variational}
Let $n\geq5$, $s_g=\mathrm{const}>0$, and suppose that~\eqref{eq:petersen_bound} holds. If either
\begin{equation}\label{eq:petersen_variational}
 D\mathcal Q_g(-2\mathcal P_g(\Ric_g^0))\ne0
 \quad\text{or}\quad
 D\mathcal S_g(-2\mathcal P_g(\Ric_g^0))\ne\frac{2s_g^2\Vol_g}{n(n-1)},
\end{equation}
then the universal cover of $M$ is a compact rational homology sphere. In particular, strict negativity of the first derivative in~\eqref{eq:petersen_variational} suffices. If $n$ is even and $M$ is orientable, the manifold $M$ itself is a simply connected rational homology sphere.
\end{theorem}
\begin{proof}
By~\cite[Theorem~1.1(3)]{LiMatinpourPetersen2026}, a noncompact universal cover would be $\mathbb R\times S^{n-1}(c)$. There the Ricci endomorphism has eigenvalues $0,s_g/(n-1),\ldots,s_g/(n-1)$, so $|\Ric_g^0|^2=s_g^2/(n(n-1))$. The cylinder has zero initial relative curvature variation (Theorem~\ref{thm:relative_all_n}), and $D\mathcal S_g(h)=2E(g)=2s_g^2\Vol_g/(n(n-1))$. Either condition in~\eqref{eq:petersen_variational} excludes the cylinder. The remaining conclusions, including simple connectivity in the even-dimensional orientable case, are precisely the finite fundamental group alternative of the cited theorem.
\end{proof}

\begin{theorem}[Spherical rigidity under the upper intermediate Ricci bound]\label{thm:petersen_lcf}
Let $(M^n,g)$ be closed, connected and locally conformally flat, $n\geq5$, with constant positive scalar curvature. Suppose~\eqref{eq:petersen_bound} holds. Then its universal Riemannian cover is isometric to $S^n(\kappa)$ or $\mathbb R\times S^{n-1}(c)$, with the constants of Theorem~\ref{thm:relative_all_n}. Moreover, the following conditions are equivalent:
\begin{enumerate}
\item[(i)] $g$ has constant positive sectional curvature;
\item[(ii)] inequality~\eqref{eq:petersen_bound} is strict at some point;
\item[(iii)] $E(g)<s_g^2\Vol_g/(n(n-1))$;
\item[(iv)] $D\mathcal S_g(-2\mathcal P_g(\Ric_g^0))=0$.
\end{enumerate}
Thus, in this conformally flat constant-scalar-curvature class, the strict upper intermediate Ricci bound forces spherical geometry of the original metric, rather than only the rational homology conclusion.
\end{theorem}
\begin{proof}
At any point, let $\lambda_1\leq\cdots\leq\lambda_n$ be the Ricci eigenvalues. Since $W_g=0$, the sectional curvatures in an eigenframe satisfy
\[
 K(e_i,e_j)=\frac{\lambda_i+\lambda_j-s_g/(n-1)}{n-2},\qquad i\ne j.
\]
Apply~\eqref{eq:petersen_bound} to the triple with eigenvalues $\lambda_n,\lambda_{n-1},\lambda_{n-2}$. This gives
\[
 2\lambda_n+\lambda_{n-1}+\lambda_{n-2}\leq\frac{4s_g}{n-1}.
\]
Since $n-2\geq3$, the average of $\lambda_3,\ldots,\lambda_n$ is bounded above by the average of the three largest eigenvalues, which in turn is no larger than their weighted average $(2\lambda_n+\lambda_{n-1}+\lambda_{n-2})/4$. Thus $\sum_{i=3}^n\lambda_i\leq(n-2)s_g/(n-1)$ and $\lambda_1+\lambda_2\geq s_g/(n-1)$. The minimum of the trace of the Ricci endomorphism on a two-plane is $\lambda_1+\lambda_2$; the conformally flat curvature decomposition therefore gives $K_g\geq0$ on every two-plane. If~\eqref{eq:petersen_bound} is strict at a point, $K_g>0$ on every two-plane there.

Local conformal flatness and constancy of $s_g$ imply that $\Ric_g^0$ is a Codazzi tensor. The Bochner identity for this trace-free Codazzi tensor (cf.~\cite{Besse1987,BergerEbin,Catino2016}) is
\begin{equation}\label{eq:petersen_codazzi}
 \tfrac12\Delta_g|\Ric_g^0|^2=|\nabla\Ric_g^0|^2+
 \sum_{i<j}K(e_i,e_j)(\lambda_i-\lambda_j)^2.
\end{equation}
Integration and $K_g\geq0$ yield $\nabla\Ric_g^0=0$. If there is a single Ricci eigenvalue, the metric is Einstein and conformally flat, hence has constant positive sectional curvature. Otherwise, different parallel eigendistributions have zero mixed sectional curvature. The curvature formula shows that any pair of distinct eigenvalues has sum $s_g/(n-1)$, so there are at most two distinct eigenvalues. If both multiplicities were at least two, the curvatures within the two eigendistributions would have opposite strict signs, which is impossible. The one-dimensional factor has zero Ricci curvature and the other is of constant sectional curvature $s_g/((n-1)(n-2))$. The de Rham decomposition then gives the cylinder. The cylinder realizes equality everywhere in~\eqref{eq:petersen_bound}, while a positive space form satisfies it strictly everywhere. Its energy is $s_g^2\Vol_g/(n(n-1))$, whereas the energy of the space form is zero. These observations and $D\mathcal S_g(h)=2E(g)$ prove all equivalences.
\end{proof}

\begin{corollary}[A sufficient Ricci-norm condition]\label{cor:petersen_norm}
Let $n\geq5$ and let $g$ be a locally conformally flat metric of constant positive scalar curvature on a connected closed manifold. If
\begin{equation}\label{eq:petersen_norm}
 |\Ric_g^0|^2\leq\frac{8s_g^2}{n(n-1)^2(3n-8)}
\end{equation}
everywhere, then $g$ has constant positive sectional curvature.
\end{corollary}
\begin{proof}
For any orthonormal triple, the traceless Ricci contribution to the sum of two sectional curvatures is bounded by $\sqrt{6-16/n}|\Ric_g^0|/(n-2)$: the trace-free part of the diagonal weight $(2,1,1,0,\ldots,0)$ has squared norm $6-16/n$. Consequently
\[
 \tfrac12\operatorname{Ric}^{2}(R_g)\leq\frac{s_g}{n(n-1)}+
 \frac{\sqrt{6-16/n}}{2(n-2)}|\Ric_g^0|.
\]
The hypothesis gives~\eqref{eq:petersen_bound}. By Theorem~\ref{thm:petersen_lcf}, it remains to exclude the cylinder. For $n\geq5$ one has $8/((n-1)(3n-8))<1$, so~\eqref{eq:petersen_norm} excludes the cylindrical value $|\Ric_g^0|^2=s_g^2/(n(n-1))$ everywhere. The conclusion follows without a separate strictness assumption in~\eqref{eq:petersen_norm}.
\end{proof}

The orthogonal decomposition of the Ricci tensor gives the identity
\[
 |\Ric_g|^2=|\Ric_g^0|^2+\frac{s_g^2}{n}.
\]
Thus the cylindrical threshold in arbitrary dimension has the equivalent two-sided Ricci-norm formulation
\begin{equation}\label{eq:ricci_norm_interval}
 \frac{s_g^2}{n}\leq |\Ric_g|^2\leq\frac{s_g^2}{n-1}.
\end{equation}
The lower bound holds for every metric, with equality precisely at points where the Ricci tensor is proportional to the metric. The upper bound is equivalent to $|\Ric_g^0|^2\leq s_g^2/(n(n-1))$.

\begin{corollary}[The sharp cylindrical Ricci threshold]\label{cor:sharp_cylindrical_threshold}
Let $(M^n,g)$, $n\geq3$, be closed, connected and locally conformally flat, with constant positive scalar curvature. If
\[
 |\Ric_g^0|^2\leq \frac{s_g^2}{n(n-1)}
\]
everywhere, or equivalently if~\eqref{eq:ricci_norm_interval} holds everywhere, then its universal Riemannian cover is spherical or cylindrical as in Theorem~\ref{thm:relative_all_n}. If the bound is strict at some point, the metric has constant positive sectional curvature.
\end{corollary}
\begin{proof}
This is a pointwise consequence of the classical integral pinching theorem in~\cite{Catino2016}. It also follows directly from the Codazzi identity~\eqref{eq:petersen_codazzi}. In an eigenframe of $T=g^{-1}\Ric_g^0$, substituting the conformally flat formula for $K$ into that identity gives
\[
 \tfrac12\Delta_g|\Ric_g^0|^2=|\nabla\Ric_g^0|^2+
 \frac{n}{n-2}\tr(T^3)+\frac{s_g}{n-1}|\Ric_g^0|^2.
\]
Indeed $\sum_{i<j}(a_i-a_j)^2=n\sum_i a_i^2$ and $\sum_{i<j}(a_i+a_j)(a_i-a_j)^2=n\sum_i a_i^3$ for trace-free eigenvalues $a_i$. The cubic inequality used in Theorem~\ref{thm:relative_all_n} bounds the last two terms below by
\[
 \frac{|\Ric_g^0|^2}{n-1}\bigl(s_g-\sqrt{n(n-1)}|\Ric_g^0|\bigr)\geq0.
\]
Integration implies parallel Ricci curvature and equality in this bound. If $\Ric_g^0$ vanishes then $g$ is a positive space form; otherwise the cubic equality gives exactly the cylindrical spectrum, and de Rham decomposition and conformal flatness give the cylinder. The strict condition excludes the latter.
\end{proof}

The norm condition~\eqref{eq:petersen_norm} is a sufficient algebraic route to the intermediate Ricci bound. For locally conformally flat metrics of constant positive scalar curvature, classical Ricci pinching results (see~\cite{Catino2016}) give spherical rigidity under weaker norm assumptions. The point of Theorem~\ref{thm:petersen_lcf} is the classification under the intermediate Ricci inequality itself and its exact relation to the harmonic variational quantities.

\subsection{Sectional and traceless Ricci pinching in dimension three}

The sectional curvature hypothesis of Li, Matinpour and Petersen~\cite[Corollary~1.2]{LiMatinpourPetersen2026} is $K_g(\sigma)\leq s_g/((n-1)(n-2))$ for every two-plane $\sigma$. Although that corollary assumes $n\geq5$, its algebraic hypothesis has a direct interpretation in dimension three, where the full curvature tensor is determined by the Ricci tensor. The following proposition relates this hypothesis to the cylindrical threshold in our relative Ricci functional.

\begin{proposition}[Three-dimensional sectional and Ricci pinching]\label{prop:three_petersen}
Let $(M^3,g)$ have positive scalar curvature. At each point, the condition
\begin{equation}\label{eq:three_petersen}
 K_g(\sigma)\leq\frac{s_g}{2}\qquad\text{for every two-plane }\sigma
\end{equation}
is equivalent to $\Ric_g\geq0$, or equivalently to $\Ric_g^0\geq-(s_g/3)g$. Strict inequality on every two-plane is equivalent to positive Ricci curvature at that point. The quadratic condition
\begin{equation}\label{eq:three_cylindrical}
 |\Ric_g^0|^2\leq\frac{s_g^2}{6}
\end{equation}
is equivalent to the two-sided pinching of the Ricci norm
\begin{equation}\label{eq:three_ricci_norm_interval}
 \frac{s_g^2}{3}\leq |\Ric_g|^2\leq\frac{s_g^2}{2}.
\end{equation}
Either form implies~\eqref{eq:three_petersen}, with strict inequality on every two-plane wherever the upper bound in~\eqref{eq:three_ricci_norm_interval} is strict. The converse implication is false. If~\eqref{eq:three_cylindrical} holds, the Ricci tensor has a zero eigenvalue if and only if its spectrum is $(0,s_g/2,s_g/2)$. In terms of the eigenvalues $K_1,K_2,K_3$ of the curvature operator on two-forms, condition~\eqref{eq:three_cylindrical} is equivalent to
\begin{equation}\label{eq:three_sigma2}
 K_1K_2+K_1K_3+K_2K_3\geq0.
\end{equation}
\end{proposition}
\begin{proof}
The identity $|\Ric_g|^2=|\Ric_g^0|^2+s_g^2/3$ gives the equivalence of~\eqref{eq:three_cylindrical} and~\eqref{eq:three_ricci_norm_interval}. Equality in the lower bound is equivalent to $\Ric_g^0=0$ at the point. The upper bound is attained by the round cylinder; pointwise equality alone does not force the cylindrical spectrum, unless the Ricci tensor has a zero eigenvalue. If the lower equality holds everywhere on a connected three-manifold, Schur's lemma gives constant sectional curvature.

For an orthonormal triple $X,Y,Z$ the three-dimensional curvature decomposition gives
\[
 K_g(X,Y)=\Ric_g(X,X)+\Ric_g(Y,Y)-\tfrac12s_g
 =\tfrac12s_g-\Ric_g(Z,Z).
\]
Thus~\eqref{eq:three_petersen} is precisely nonnegativity of the Ricci tensor. By trace-freeness and the Cauchy--Schwarz inequality,
\[
 |\Ric_g^0(Z,Z)|=\big|\langle\Ric_g^0,Z^\flat\otimes Z^\flat-\tfrac13g\rangle\big|
 \leq\sqrt{\tfrac23}\,|\Ric_g^0|.
\]
Consequently~\eqref{eq:three_cylindrical} gives
\[
 \Ric_g(Z,Z)\geq\frac{s_g}{3}-\sqrt{\frac23}\,|\Ric_g^0|\geq0.
\]
If the Ricci tensor has a zero eigenvalue, both inequalities are equalities. Equality in Cauchy--Schwarz with negative sign gives $\Ric_g^0=-(s_g/2)(Z^\flat\otimes Z^\flat-g/3)$ and hence the indicated spectrum. Conversely this spectrum realizes equality in~\eqref{eq:three_cylindrical} and has a zero eigenvalue. The converse implication from~\eqref{eq:three_petersen} fails even for the positive-Ricci Berger metric of Section~\ref{sec:berger} with $a=1$, $b=7/4$: its Ricci eigenvalues are $1/2,1/2,7/2$, so $s_g=9/2$ and $|\Ric_g^0|^2=6>27/8=s_g^2/6$.

In a Ricci eigenframe the complementary sectional curvatures are the curvature-operator eigenvalues $K_i=s_g/2-\lambda_i$, where $\lambda_i$ are the Ricci eigenvalues. Hence $\sum_i K_i=s_g/2$ and
\[
 |\Ric_g^0|^2=\sum_{i=1}^3(K_i-s_g/6)^2
 =\sum_{i=1}^3K_i^2-\frac{s_g^2}{12}.
\]
This yields the equivalence of~\eqref{eq:three_cylindrical} and~\eqref{eq:three_sigma2}.
\end{proof}

\begin{corollary}[Spherical topology under the cylindrical Ricci threshold]\label{cor:three_petersen_sphere}
Let $(M^3,g)$ be closed and connected with $s_g>0$. Suppose that $|\Ric_g|^2\leq s_g^2/2$ holds everywhere and is strict at some point, or equivalently that~\eqref{eq:three_cylindrical} holds everywhere and is strict at some point. Then $M$ is diffeomorphic to a spherical space form. In particular, if $M$ is simply connected, it is diffeomorphic to $S^3$. If in addition $s_g$ is constant, the harmonic traceless Ricci direction satisfies
\begin{equation}\label{eq:three_petersen_variation}
 D\mathcal S_g(-2\mathcal P_g(\Ric_g^0))<\frac{s_g^2}{3}\Vol_g.
\end{equation}
The upper coefficient $1/2$ in~\eqref{eq:three_ricci_norm_interval}, equivalently $1/6$ in~\eqref{eq:three_cylindrical} (with strictness at some point), is optimal, as is the corresponding coefficient $1/3$ in the strict variational criterion of Theorem~\ref{thm:sharp_harmonic_pinching} for constant positive scalar curvature.
\end{corollary}
\begin{proof}
Proposition~\ref{prop:three_petersen} gives nonnegative Ricci curvature everywhere and positive Ricci curvature at one point. The ordinary Ricci flow preserves nonnegative Ricci curvature in dimension three. Positivity at that point persists for small time by continuity, and Hamilton's strong maximum principle then gives positive Ricci curvature everywhere for sufficiently small positive time (cf.~\cite[Chapter~5, \S5]{ChowLuNi2006}). Hamilton's sphere theorem~\cite{Hamilton1982} yields the asserted diffeomorphism type. When $s_g$ is constant, $\mathcal P_g(\Ric_g^0)=\Ric_g^0$ and Proposition~\ref{prop:total_scalar} gives $D\mathcal S_g(-2\Ric_g^0)=2E(g)$. Integrating~\eqref{eq:three_cylindrical}, using strictness on an open set, gives~\eqref{eq:three_petersen_variation}. On the round product $S^1\times S^2(c)$ both bounds are attained identically, but its fundamental group is infinite. This proves sharpness.
\end{proof}

The spherical conclusion of Corollary~\ref{cor:three_petersen_sphere} uses Hamilton's theorem, not an extension of the dimension range of~\cite[Corollary~1.2]{LiMatinpourPetersen2026}. It does not require local conformal flatness or constant scalar curvature. In particular, it is a topological conclusion and does not assert constant sectional curvature of the initial metric. At constant positive scalar curvature, its integral inequality is exactly the energy threshold in Theorem~\ref{thm:sharp_harmonic_pinching}, obtained from the integral theorem of Wang and Wei~\cite{WangWei2026}. That integral criterion does not require pointwise pinching. The cylindrical equality geometry thus connects the algebraic upper sectional curvature condition, the relative Ricci dissipation in Theorem~\ref{thm:relative_dissipation}, and the harmonic first variation of total scalar curvature.

\subsection{Stable minimal hypersurfaces and harmonic deformations}

The second variation of area of a closed stable minimal hypersurface $\Sigma^{n-1}\subset M$ admitting a global unit normal field $\nu$ gives (cf.~\cite{SchoenYau1979})
\begin{equation}\label{eq:minimal_stability}
 \int_\Sigma\bigl(|\nabla^\Sigma f|^2-(\Ric_g(\nu,\nu)+|\mathrm{II}|^2)f^2\bigr)\,dv_\Sigma\geq0,
\end{equation}
for every smooth function $f$ on $\Sigma$. Here $\mathrm{II}$ is its second fundamental form. The harmonic deformation~\eqref{eq:rigidity_harmonic_curve} turns this stability inequality into a quantitative statement about the variation of the induced volume.

\begin{theorem}[Area decrease of stable minimal hypersurfaces]\label{thm:minimal_area_harmonic}
Let $(M^n,g)$ have constant positive scalar curvature, and let $\Sigma$ be a closed stable minimal hypersurface admitting a global unit normal field. Along the finite harmonic deformation $G(t)$ of~\eqref{eq:rigidity_harmonic_curve}, with exactly constant ambient volume,
\begin{equation}\label{eq:minimal_area_decrease}
 \left.\frac{d}{dt}\Vol_{G(t)}(\Sigma)\right|_{t=0}
 \leq-\frac{s_g}{n}\Vol_g(\Sigma)-\int_\Sigma|\mathrm{II}|^2\,dv_\Sigma<0.
\end{equation}
Moreover, $g$ is not Einstein, and the total scalar curvature of $G(t)$ strictly increases for sufficiently small positive $t$. Hence the deformation increases the ambient Einstein--Hilbert functional and strictly decreases the volume of the fixed hypersurface, while preserving the ambient volume.
\end{theorem}
\begin{proof}
In~\eqref{eq:minimal_stability} take $f=1$, obtaining
\[
 \int_\Sigma(\Ric_g(\nu,\nu)+|\mathrm{II}|^2)\,dv_\Sigma\leq0.
\]
For the induced volume of the fixed hypersurface, $G'(0)=h=-2\Ric_g^0$ gives
\[
 \left.\frac{d}{dt}\Vol_{G(t)}(\Sigma)\right|_{t=0}
 =\tfrac12\int_\Sigma\tr_{T\Sigma}h\,dv_\Sigma
 =\int_\Sigma\Ric_g^0(\nu,\nu)\,dv_\Sigma,
\]
because $\tr_g\Ric_g^0=0$. Substituting $\Ric_g^0=\Ric_g-(s_g/n)g$ proves~\eqref{eq:minimal_area_decrease}. If $g$ were Einstein, the stability inequality with $f=1$ would be violated since $s_g>0$. Therefore $E(g)>0$ and $D\mathcal S_g(h)=2E(g)>0$. Smoothness gives the two strict finite inequalities. No assertion about minimality or stability of the fixed hypersurface at later parameters is needed.
\end{proof}

\begin{corollary}[Sharp obstruction on a stable hypersurface]\label{cor:minimal_pinching}
Under the hypotheses of Theorem~\ref{thm:minimal_area_harmonic},
\begin{equation}\label{eq:minimal_pinching_L1}
 \int_\Sigma|\Ric_g^0|\,dv_\Sigma\geq
 \frac{s_g}{\sqrt{n(n-1)}}\Vol_g(\Sigma)
 +\sqrt{\frac n{n-1}}\int_\Sigma|\mathrm{II}|^2\,dv_\Sigma.
\end{equation}
In particular,
\begin{equation}\label{eq:minimal_pinching_L2}
 \frac{1}{\Vol_g(\Sigma)}\int_\Sigma|\Ric_g^0|^2\,dv_\Sigma
 \geq\frac{s_g^2}{n(n-1)}.
\end{equation}
The constant in~\eqref{eq:minimal_pinching_L2} is optimal. Equality is attained on the product $S^1\times S^{n-1}(c)$ by a slice $\{p\}\times S^{n-1}(c)$. In any equality case the hypersurface is totally geodesic, $\Ric_g(\nu,\nu)=0$ along it, and the Ricci eigenvalues along it are $0,s_g/(n-1),\ldots,s_g/(n-1)$, with $\nu$ in the zero eigenspace.
\end{corollary}
\begin{proof}
For a unit vector $\nu$, the Cauchy--Schwarz inequality applied to the trace-free part of $\nu^\flat\otimes\nu^\flat$ yields $-\Ric_g^0(\nu,\nu)\leq\sqrt{(n-1)/n}|\Ric_g^0|$. Apply the stability estimate with $f=1$ and integrate this algebraic inequality to get~\eqref{eq:minimal_pinching_L1}. The integral Cauchy--Schwarz inequality gives~\eqref{eq:minimal_pinching_L2}. Equality forces $\mathrm{II}=0$, constant $|\Ric_g^0|=s_g/\sqrt{n(n-1)}$ on $\Sigma$, and pointwise equality in the algebraic estimate. Hence $\Ric_g^0$ has eigenvalue $-s_g/n$ in the normal direction and $s_g/(n(n-1))$ in tangential directions, proving the stated equality conditions. On the product the slice is totally geodesic and stable, since the normal Ricci curvature vanishes, and it realizes the required eigenvalues. This also proves optimality.
\end{proof}

\begin{corollary}[A geometric consequence of nonzero first Betti number]\label{cor:homology_slice}
Suppose that $M$ is orientable, $3\leq n\leq7$, $s_g$ is a positive constant, and $b_1(M)>0$. Then there exists a smooth closed stable minimal hypersurface with a global unit normal field on which the average ambient squared traceless Ricci norm is at least $s_g^2/(n(n-1))$.
\end{corollary}
\begin{proof}
By Poincar\'e duality a nonzero first Betti number yields a nonzero integral homology class of dimension $n-1$. An integral area-minimizing representative exists; in ambient dimensions at most seven its support consists of smooth embedded oriented minimal hypersurfaces with positive integer multiplicities (the regularity range used in the method of Schoen and Yau~\cite{SchoenYau1979}). Any connected component is stable and has a global unit normal by orientability of the component and the ambient manifold. Apply Corollary~\ref{cor:minimal_pinching} to such a component.
\end{proof}

The curvature norms in~\eqref{eq:minimal_pinching_L1}--\eqref{eq:minimal_pinching_L2} are those of the ambient tensor, integrated over the hypersurface. In particular, no closed stable minimal hypersurface with a global unit normal can lie entirely in a region where $|\Ric_g^0|^2<s_g^2/(n(n-1))$. The same constant occurs in the higher-dimensional dissipation identity~\eqref{eq:relative_all_n} and in the cylindrical equality geometry of~\eqref{eq:petersen_bound}. This relates the harmonic variational geometry to both the minimal-hypersurface obstruction and upper intermediate Ricci pinching. The scalar-flat deformation, the spherical and product rigidity statements, and the hypersurface inequalities are finite or initial-variation results; none uses global existence of the projected flow.

\section*{Declarations}

\noindent\textbf{Funding.} The authors received no specific funding for this research.

\noindent\textbf{Conflict of interest.} The authors declare that they have no competing interests.

\noindent\textbf{Data availability.} No datasets were generated or analysed in this theoretical study. Data sharing is not applicable.

\noindent\textbf{Ethics approval and consent to participate.} Not applicable.

\noindent\textbf{Consent for publication.} Not applicable.

\noindent\textbf{Use of AI.} AI-assisted tools, including ChatGPT (OpenAI), were used to assist with mathematical arguments and their verification, bibliographic research, translation, and editorial preparation of the manuscript. The authors assume full responsibility for the mathematical content and the final text.

\end{document}